\documentclass[twocolumn]{autart}    

\usepackage{enumitem}
\usepackage{amsmath,amssymb,amsfonts}
\usepackage{algorithm,algorithmic}
\usepackage{graphicx}
\usepackage{textcomp}
\usepackage{cases}
\usepackage[hidelinks,setpagesize=false,bookmarks=false]{hyperref}

\newcommand{\R}{\mathbb{R}}
\newcommand{\E}{\mathbb{E}}
\newcommand{\Prob}{\mathbb{P}}
\newcommand{\Fcal}{\mathcal{F}}

\newcommand{\norm}[1]{\left\lVert #1 \right\rVert}
\newcommand{\abs}[1]{\left\lvert #1 \right\rvert}
\newcommand{\tr}{\mathrm{tr}}
\newtheorem{assumption}{Assumption}
\newtheorem{remark}{Remark}
\newtheorem{lemma}{Lemma}
\newtheorem{theorem}{Theorem}
\newtheorem{corollary}{Corollary}
\begin{document}

\begin{frontmatter}

\title{Asymptotically Efficient Projection-Free Recursive Identification with Binary-Valued Observations\thanksref{footnoteinfo}} 

\thanks[footnoteinfo]{The work is supported by National Natural Science Foundation of China under Grants 62603667, T2293770 and 62433020, the Postdoctoral Fellowship Program of CPSF under Grant Number GZC20261879.
This paper was not presented at any IFAC meeting. Corresponding author Yanlong Zhao.}

\author[AMSS]{Xin Li}\ead{lixin2020@amss.ac.cn},    
\author[AMSS]{Mingjie Shao}\ead{mingjieshao@amss.ac.cn},               
\author[Zhongyuan,AMSS]{Ji-Feng Zhang}\ead{jif@iss.ac.cn},  
\author[AMSS]{Yanlong Zhao}\ead{ylzhao@amss.ac.cn}

\address[AMSS]{State Key Laboratory of Mathematical Sciences, Academy of Mathematics and Systems Science, Chinese Academy of Sciences, Beijing 100190, China}  
\address[Zhongyuan]{School of Automation and Electrical Engineering, Zhongyuan University of Technology, Zhengzhou 450007, China}             


\begin{abstract}                          
This paper studies the asymptotically efficient recursive identification of linear regression systems with binary-valued observations under bounded persistent excitations.
Existing asymptotically efficient recursive algorithms typically require prior knowledge of a bounded set containing the true parameter, which limits their applicability to systems for which reliable parameter bound is difficult to obtain.
To address this limitation, a two-step projection-free recursive algorithm is proposed: the first step employs an adaptive scalar step size to obtain a consistent estimate, while the second step introduces an information-based correction to compensate for the estimation error from the first step and achieve asymptotic efficiency.
The proposed algorithm also avoids the computational burden of solving a constrained optimization problem associated with time-varying matrix-weighted projection at each update.
The main analytical difficulty is to control the estimation error and the estimated information matrix jointly.
A cumulative analysis based on the information-weighted estimation error is proposed and asymptotic efficiency is established to avoid imposing the additional noise-density condition used in previous stepwise analysis.
It is proved that the proposed algorithm is asymptotically normal, and its asymptotic error covariance attains the Cram\'{e}r-Rao lower bound. Moreover, the almost sure convergence rate is also established. 
A numerical example with feedback-dependent regressors illustrates the theoretical results and the performance of the proposed algorithm.
\end{abstract}

\end{frontmatter}

\section{Introduction}

With the development of information technology and digital communication, set-valued systems have become increasingly prevalent in modern engineering applications \cite{le2010system,le2003system}.
A set-valued system is one in which only quantized output information is available, as in low-cost industrial sensors \cite{Gagliardi2021An,wang2002prediction}, bandwidth-limited wireless sensor networks \cite{Luo2005Universal,Ribeiro2006Bandwidth1,Ribeiro2006Bandwidth2,xiao2005Universal}, digital communication devices \cite{cover2006elements,He2018adaptive}, radar target indication systems \cite{wang2016radar}, and complex disease diagnosis \cite{bi2015svsi,Bi2021Efficient}. 
When only two output categories are available, the system is referred to as a binary-valued system, which is the simplest and most practically relevant sensing architecture \cite{Walden1999ADC}.
Consequently, identification methods developed for precisely observed systems are not directly applicable \cite{Ljung1983TA}, and recursive identification from binary-valued data has become a fundamental problem in system identification \cite{le2010system}, adaptive estimation \cite{Zhang2025Asymptotically}, and feedback control \cite{li2021Suboptimal}.

Over the past two decades, identification with set-valued observations has attracted sustained attention \cite{Carbone2020Quick,Casini2011Input,godoy2011identification,you2015recursive}, and a broad range of methods has been developed, including the empirical-measure method \cite{Wang2007Asymptotically,le2003system}, the expectation-maximization method \cite{godoy2011identification,zhao2016iterative}, the near maximum likelihood method \cite{Choi2016Near}, the sign-error-type algorithm \cite{guo2014id,Wang2022AUI}, the stochastic approximation algorithm \cite{guo2013recursive,Ke2024RI} and the Newton-type algorithms \cite{Bercu2020An,Wang2024Asymptotically,Zhang2023Adaptive,Zhang2025Asymptotically}. 
These studies have produced important results on consistency, convergence rates, and asymptotic efficiency.

The quantized identification problem is inherently difficult because set-valued observations carry significantly less information than precise measurements, making asymptotic efficiency particularly noteworthy. 
An asymptotically efficient identification algorithm has an error covariance that approaches the Cram\'{e}r--Rao lower bound (CRLB) as the sample size tends to infinity, with the CRLB providing a theoretical benchmark for statistical optimality. 
However, establishing this property for recursive identification with binary-valued observations is challenging due to the strong nonlinearity introduced by quantization.


Early studies on identification with binary-valued observations mainly focused on periodic or specially structured inputs. 
Under such settings, empirical-measure methods \cite{le2003system} and quasi-convex combination schemes \cite{Wang2007Asymptotically} were developed, and their asymptotic efficiency was established. 
These results provided an important foundation for quantized system identification.

When moving to bounded persistent excitations, which are relevant to adaptive and feedback systems, both algorithm design and theoretical analysis become more challenging. 
Under bounded persistent excitations, an innovation term was constructed using the noise distribution and a recursive projection algorithm for finite impulse response (FIR) system with binary-valued observations was proposed \cite{guo2013recursive}. The projection requires the unknown parameter to lie in a known compact set, and the mean square convergence rate was sharpened to $O(k^{-1})$ in \cite{wang2018Con}, where $k$ is the sample size. 
Subsequently, \cite{Ke2024RI} developed a projection-free stochastic approximation algorithm and established the almost sure rate $O(\sqrt{(\log\log k)/k})$.
These are the optimal orders of convergence under bounded persistent excitations.
However, these algorithms use bounded innovation terms.
To improve transient performance, a projection-free likelihood-based recursive algorithm was developed \cite{Li2025Recursive}.


These convergence rates do not by themselves establish asymptotic efficiency, motivating the development of recursive algorithms with information-based matrix gains.
For first-order FIR systems, a quasi-Newton recursive projection algorithm was shown to be asymptotically efficient \cite{zhang2021asymptotically}.
For higher-order FIR systems, asymptotic efficiency was established using an information-based time-varying projection algorithm under an additional restrictive condition on the noise density \cite[Theorem 4.1]{Wang2024Asymptotically}, and was subsequently extended to more general input conditions \cite{Zhang2025Asymptotically}.
A common limitation of these algorithms is that they require a known bounded set containing the true parameter.
Such prior information is used to construct projection operator that keeps the parameter estimates uniformly bounded and facilitate the convergence analysis.
However, time-varying matrix-weighted projections \cite{Wang2024Asymptotically,Zhang2025Asymptotically} also introduce additional computational costs by requiring the solution of a constrained optimization
problem at each update.
Even the projection-free algorithm in \cite{Han2025RP}, which achieves asymptotic efficiency only for first-order FIR systems, still relies on a known upper bound on the parameter norm to construct its cut-off coefficient.
In practice, however, reliable bounds on unknown parameters may be difficult to obtain, particularly for complex systems with limited prior knowledge and these existing algorithms cannot be directly applied with their theoretical guarantees.

Therefore, this paper aims to develop an asymptotically efficient projection-free identification algorithm that requires no prior knowledge of parameter bounds.
The main contributions are summarized as follows.

\begin{itemize}
\item[i)]
A two-step projection-free recursive algorithm is proposed for asymptotically efficient identification of linear regression models with binary-valued observations:
the first step improves upon the recursion in \cite{Li2025Recursive} by introducing an adaptive step size scheme to obtain a preliminary parameter estimate, while the second step introduces an information-based correction to compensate for the estimation error and achieve asymptotic efficiency.
The proposed algorithm eliminates the dependence on prior knowledge of parameter bound \cite{zhang2021asymptotically,Wang2024Asymptotically,Zhang2025Asymptotically,Han2025RP}, making asymptotically efficient identification possible even when there is no reliable bound on the unknown parameter.
Moreover, by eliminating the time-varying matrix-weighted projection, the proposed algorithm avoids to solve the auxiliary constrained optimization problem of projection at each update.

\item[ii)]
A cumulative asymptotic analysis framework is developed to overcome the difficulty of jointly controlling the estimation error and the recursively updated information matrix in the absence of projection (see \cite[Remark~4.2]{Wang2024Asymptotically} and
\cite{Han2025RP}).
Specifically, a cumulative representation of the information-weighted estimation error is derived, in which the first-order effect of the preliminary estimation error cancels out in the conditional mean of each increment.
By establishing higher-order moment bounds for the first-step estimation error, the accumulated remainder and the information-matrix error can be controlled separately.
This analysis also dispenses with the additional restrictive condition on the noise density imposed in \cite[Theorem 4.1]{Wang2024Asymptotically}.

\item[iii)]
The asymptotic properties of the proposed estimator are established.
Specifically, the proposed estimator is proved to be asymptotically normal, and its error covariance asymptotically approaches the CRLB, where the remainder is $o(k^{-1})$.
An additional second-moment bound on information fluctuations sharpens this covariance remainder to $O(k^{-\frac{3}{2}}\log k)$. 
Moreover, the almost sure convergence rate $O(\sqrt{(\log\log k)/k})$ is established, which is of the same order as the rate in \cite{Ke2024RI}.
These results show that the proposed projection-free recursive algorithm achieves wide applicability, low computational complexity and asymptotic efficiency in a unified framework.
\end{itemize}

The rest of this paper is organized as follows. 
Section \ref{sec2} formulates the identification problem considered in this paper. 
Section \ref{sec3} introduces the proposed algorithm.
Section \ref{sec4} develops the asymptotic properties of the proposed algorithm.
In Section \ref{sec5}, a numerical example is given to demonstrate the theoretical results. 
Finally, Section \ref{sec6} concludes this paper.

\textit{Notations}. In this paper, $\mathbb R^n$ denotes the space of $n$-dimensional real vectors, and $I$ denotes the $n\times n$ identity matrix.
The notation $\|\cdot\|$ denotes the Euclidean norm for vectors
and the induced operator norm for matrices.
For matrix-valued quantities, $O(\cdot)$ and $o(\cdot)$
are understood in this operator norm.
$\tr(\cdot)$ denotes the matrix trace. 
$ \mathcal N(0,\sigma^2) $ is the normal distribution with mean $0$ and variance $ \sigma^2 $. $\mathbf 1_{\{\cdot\}}$ denotes the indicator function. $\xrightarrow{d}$ and $\xrightarrow{p}$ denote convergence in distribution and in probability, respectively. 

\vspace{-1mm}
\section{Problem Formulation}\label{sec2}
\vspace{-1mm}
Consider the linear regression system:
\begin{equation}\label{eq:model}
y_k=\phi_k^\top \theta +d_k, k=1,2,\ldots
\end{equation}
where $\phi_k \in \R^n$ is the regressor, $\theta\in \R^n$ is the unknown but constant parameter, and $d_k$ is the system noise.
The system output $y_k$ cannot be measured directly, and can only be observed through a binary-valued sensor with a known and fixed threshold $C$, which is given by
\begin{equation}\label{eq:sign}
s_k=\left\lbrace 
\begin{aligned}
&\ 1,&y_k\geq C;\\
&-1,&y_k<C.
\end{aligned}
\right.
\end{equation}
Our goal is to estimate the unknown parameter $\theta$ utilizing the input $\phi_k$ and the binary observation $s_k$.
We have the following assumptions on the noise and input.
\begin{assumption}\label{ass:noise}
The noise sequence $\{d_{k},k\geq 1 \}$ is independent and identically distributed with $d_k\sim \mathcal N(0,\sigma^2)$, where $\sigma>0$ is known. 
\end{assumption}
\begin{assumption}\label{ass:input}
The regressor $\phi_k$ is $\Fcal_{k-1}$-measurable for every
$k\ge1$, where $\Fcal_{k-1}$ is the $\sigma$-algebra generated by $\{\phi_1,s_1,\ldots,\phi_{k-1},s_{k-1}\}$, and satisfies 
$$\sup_{k\geq 1}\|\phi_k\|\leq M<\infty, \text{a.s.}
$$
Moreover, there exist an integer $N\geq n$ and a constant $\delta>0$ such that
\begin{equation*}
\frac{1}{N}\sum_{j=1}^N \phi_{k+j}\phi_{k+j}^\top \geq \delta I,
\  \forall k\ge 0, \text{a.s.}
\end{equation*}
\end{assumption}

\begin{remark}
Let $d_k=\sigma\varepsilon_k$, where $\varepsilon_k\overset{i.i.d.}{\sim}\mathcal N(0,1)$. The cumulative distribution function and probability density function of $\varepsilon_k$ are denoted as $F(\cdot)$ and $f(\cdot)$, respectively.
\end{remark}

\begin{remark}
The boundedness and persistent excitation requirements in Assumption \ref{ass:input} are consistent with those used in \cite{guo2013recursive,Li2025Recursive}.
The regressors may depend on past observations, so the
setting accommodates observation-dependent input selection.
\end{remark}

Throughout the paper, $\theta$ denotes the fixed but unknown
true parameter, whereas $\vartheta\in\mathbb R^n$ denotes a
generic candidate parameter. 
To facilitate the subsequent analysis, several basic notations associated with the binary-valued system \eqref{eq:model} and \eqref{eq:sign} are introduced. The normalized margin is defined by
\begin{equation*}
m_k(\vartheta)\triangleq \frac{\phi_k^\top\vartheta-C}{\sigma}.
\end{equation*}
For $x\in \R$, introduce
\begin{equation}\label{eq:p-rho}
\begin{aligned}
p(x)\triangleq &\ \frac{f(x)}{F(x)},\\
q(x)\triangleq &\ \frac{f(x)}{F(x)(1- F(x))}=p(x)+p(-x),
\\
\rho(x)\triangleq &\ \frac{1}{\sigma^2}\frac{f(x)^2}{F(x)(1-F(x))}.
\end{aligned}
\end{equation}
Several properties of the functions $p(\cdot)$ and $\rho(\cdot)$ are given in Appendix \ref{app:lem:mills}.

Based on the above, the conditional log-likelihood function at time $k$, together with the corresponding gradient function and information matrix, is introduced as follows. Since $d_k$ is independent of $\Fcal_{k-1}$ and $\phi_k$ is $\Fcal_{k-1}$-measurable, the conditional probabilities of $s_k$ are given by
$$
\Prob_\vartheta (s_k= 1 | \Fcal_{k - 1}) = F(m_k(\vartheta)),
$$
and
$$
\Prob_\vartheta  (s_k=-1 | \Fcal_{k -  1}) = F(- m_k(\vartheta)).
$$
Hence, the conditional log-likelihood function is given by
\begin{equation*}
L_{k}(\vartheta)\triangleq \log F\left(s_k m_k(\vartheta)\right).
\end{equation*}
Further, the gradient of the conditional log-likelihood is defined by
\begin{equation}\label{eq:gradient}
g_k(\vartheta)
\triangleq \frac{\partial L_k(\vartheta)}{\partial \vartheta}=
\frac{1}{\sigma}s_k\,p \bigl(s_km_k(\vartheta)\bigr)\phi_k,
\end{equation}
and the corresponding conditional single-sample Fisher information matrix is
\begin{equation}\label{eq:single-sample Fisher}
\begin{aligned}
I_k(\vartheta)
\triangleq -\E_\vartheta\!\left[
\frac{\partial^2 L_k(\vartheta)}{\partial\vartheta\,\partial\vartheta^\top}
\,\middle|\,\Fcal_{k-1}\right]
=\rho\bigl(m_k(\vartheta)\bigr)\phi_k\phi_k^\top.
\end{aligned}
\end{equation}
Under the true parameter $\theta$, we have
\begin{equation*}
I_k(\theta)
=\rho\bigl(m_k(\theta)\bigr)
\phi_k\phi_k^\top.
\end{equation*}
Define the random accumulated conditional information, the unconditional Fisher information, and its inverse by
\begin{equation}\label{eq:information-def}
J_k\triangleq\sum_{t=1}^k I_t(\theta),\ 
\mathcal J_k\triangleq\E[J_k],\ 
\Delta_k\triangleq\mathcal J_k^{-1},
\end{equation}
where the inverse is used whenever $\mathcal J_k$ is positive definite, as guaranteed for all sufficiently large $k$ by Assumption~\ref{ass:input}. In general, $J_k$ is random, whereas $\mathcal J_k$ and $\Delta_k$ are deterministic.
The joint log-likelihood is $\sum_{t=1}^k L_t(\vartheta)$.
Its gradient at the true parameter is
$S_k=\sum_{t=1}^k g_t(\theta)$, and
$\{S_k,\mathcal F_k\}$ is a martingale.
\begin{equation*}
\E[S_kS_k^\top]=\sum_{t=1}^k\E[I_t(\theta)]=\mathcal J_k.
\end{equation*}
Thus $\Delta_k$ is the CRLB for the covariance of unbiased estimators. It serves as the asymptotic efficiency benchmark below.  For deterministic regressors, $\mathcal J_k=J_k$.

\section{Identification Algorithm}\label{sec3}
In this section, we explain the rationale behind the proposed algorithm.
The starting point is the conditional mean identity
$
\E[g_k(\theta)|\Fcal_{k-1}]=0
$
for the likelihood gradient, which motivates estimating $\theta$ through the cumulative gradient equation
$\sum_{t=1}^k g_t(\vartheta)=0$.
Since the gradient is strongly nonlinear, and the Fisher information matrix required for an efficient Newton-type estimation depends on the unknown parameter itself, it is difficult to provide a direct recursive construction based on this equation.

To address this difficulty, we separate global convergence from asymptotic efficiency and design the projection-free two-step recursive scheme in \eqref{eq:algorithm}.
The first step is a localization estimator \eqref{eq:pilot}, built on our previous work \cite{Li2025Recursive}, and is used to drive the estimate toward the true parameter.
The second step then uses the localization estimator as an anchor, recursively updates an estimated Fisher information matrix \eqref{eq:Jhat}, and performs an efficiency-restoring correction based on a linearization of the gradient, leading to the update \eqref{eq:thetahat}.

The likelihood gradient at the true parameter, $g_k(\theta)$, has zero
conditional mean and provides the natural martingale term
for the asymptotic analysis.
However, it is unavailable because $\theta$ is unknown. 
The localization estimate allows us to evaluate
$g_k(z_{k-1})$.
A naive replacement of $g_k(\theta)$ by $g_k(z_{k-1})$ is not sufficient. Indeed, by Taylor's expansion, when $z_{k-1}$ is close to $\theta$, the conditional mean of the gradient admits the local expansion
$$
\E\!\left[g_k \!(z_{k-1})| \Fcal_{k-1}\right]
\!=\!
-\!I_k(z_{k-1})(z_{k-1}-\theta)+O(\|z_{k-1}-\theta\|^2),
$$
where $\E[g_k(\theta)| \Fcal_{k-1}]=0$.
This indicates that $g_k(z_{k-1})$ differs from the ideal increment $g_k(\theta)$ by a first-order bias between $z_{k-1}$ and $\theta$.
To account for this term, define the correction innovation
$$
h_k
\triangleq
g_k(z_{k-1})
-
I_k(z_{k-1})(\widehat\theta_{k-1}-z_{k-1}).
$$
When $z_{k-1}$ is close to $\theta$, its conditional mean satisfies
$$
\E[h_k | \Fcal_{k-1}]
=-I_k(z_{k-1})(\widehat\theta_{k-1}-\theta) +O(\|z_{k-1}-\theta\|^2).
$$
Thus, the correction converts the first-order localization error $z_{k-1}-\theta$ into the current estimation error $\widehat\theta_{k-1}-\theta$, while the remaining localization effect is of second order.
This structure is essential for the accumulated-error representation developed below.
The resulting algorithm is given by
\begin{subequations}\label{eq:algorithm}
\begin{numcases}{}
z_k \!= z_{k-1} + \frac{\beta_k}{k}\,g_k(z_{k-1}), \label{eq:pilot}\\
\widehat J_k \!= \widehat J_{k-1} + I_k(z_{k-1}), \label{eq:Jhat}\\
\widehat\theta_k \!=\! \widehat\theta_{k-1} \!+\! \widehat J_k^{-1}
\Bigl( \!g_k \!(z_{k-1}) \!-\! I_k(\!z_{k-1}\!)(\widehat\theta_{k-1}\!-\!z_{k-1})\! \Bigr)\!, \label{eq:thetahat}
\end{numcases}
\end{subequations}
where $g_k(z_{k-1})=\frac{1}{\sigma}s_k\,p \bigl(s_km_k(z_{k-1})\bigr)\phi_k$ and $I_k(z_{k-1})=\rho \bigl(m_k(z_{k-1})\bigr)\phi_k\phi_k^\top$ are given by \eqref{eq:gradient} and \eqref{eq:single-sample Fisher}, with arbitrary deterministic initial values $z_0,\widehat\theta_0\in\mathbb{R}^n$ and $\widehat J_0=\lambda I$ ($\lambda>0$).
Motivated by \cite[Remark~14]{Ke2024RI} and \cite[Remark~4]{Li2025Recursive}, we use the previous estimate to select $\beta_k$ in \eqref{eq:pilot}. 
Let $\beta_0>0$ be arbitrary, and let $M$ and $\delta$ be known bounds satisfying Assumption~\ref{ass:input}. For $b>0$, set
\begin{equation}\label{eq:pilot-gamma}
\gamma(b)\!=\!\frac{1}{\sigma^2}\min\bigg\{
 \frac{F\left(\frac{3b}{2\sigma}\right)\!-\!F\left(\frac{b}{2\sigma}\right)}{2},
 2\sqrt{\frac{2}{\pi}}\,f\left(\dfrac{3b}{2\sigma}\right)\bigg\}.
\end{equation}
For $\vartheta \in\mathbb R^n$, define
$
 b(\vartheta)=\max\{\sigma,2(M\|\vartheta\|+|C|)\},
 B(\vartheta)=\frac{1}{2\beta_0\delta\gamma(b(\vartheta))}$,
and the step size
\begin{equation}\label{eq:pilot-gain}
 \beta_k=\beta_0\min\left\{k^{\frac{1}{4}},
 \left\lceil B(z_{k-1})\!+\!\frac{1}{\log(k\!+\!1)}\right\rceil
 \right\},  k\ge1.
\end{equation}
Here $\lceil x\rceil$ denotes the smallest integer not less than $x$.
$\beta_k$ is $\Fcal_{k-1}$-measurable and requires no prior bound on $\theta$. 
The upper bound $k^{\frac{1}{4}}$ prevents excessive step size during the initial updates, while $\frac{1}{\log(k+1)}$ is introduced to avoid repeated switching of the gain when $B(\theta)$ is an integer, ensuring that $\beta_k$ eventually becomes constant almost surely, as established in Theorem~\ref{thm:pilot-high}.

\begin{remark}
Direct inversion of $\widehat J_k$ would require
$O(n^3)$ arithmetic operations.
Since the information update is rank one, the Sherman--Morrison formula allows its inverse to be updated recursively as
\begin{equation*}
\widehat J_k^{-1}
=
\widehat J_{k-1}^{-1}
-
\frac{
\rho\bigl(m_k(z_{k-1})\bigr) \widehat J_{k-1}^{-1}\phi_k\phi_k^\top \widehat J_{k-1}^{-1}
}{
1+\rho\bigl(m_k(z_{k-1})\bigr) \phi_k^\top \widehat J_{k-1}^{-1}\phi_k
},\  \widehat J_0^{-1}\! = \! \lambda^{-1} I.
\end{equation*}
The inverse update therefore requires $O(n^2)$ arithmetic operations per iteration. Besides, $ \widehat J_0 = \lambda I$ ($\lambda>0$) is introduced to ensure that the inverse of $\widehat{J}_k$ is well-defined.
\end{remark}

\vspace{-2mm}
\section{Properties of the Identification Algorithm}\label{sec4}
\vspace{-3mm}
In this section, the properties of the proposed two-step recursive identification algorithm \eqref{eq:algorithm} are analyzed. 
Specifically, the basic convergence and moment properties of the localization estimator \eqref{eq:pilot} are developed.
Then, the local gradient expansions and information matrix estimates required for the asymptotic analysis are derived.
Finally, based on these preparatory results, the asymptotic properties of the proposed algorithm are established.

Throughout this section, the following estimation error notations are used:
\begin{equation*}
\tilde{z}_k\triangleq z_k-\theta,
\quad
\tilde{\theta}_k\triangleq \widehat\theta_k-\theta.
\end{equation*}

\vspace{-3mm}
\subsection{Properties of the localization estimator}

The localization recursion \eqref{eq:pilot}, which serves as the anchor of the proposed two-step algorithm, is analyzed first.

\begin{theorem}\label{thm:pilot-high}
Under Assumptions~\ref{ass:noise} and~\ref{ass:input}, for any $\beta_0>0$, the estimator generated by \eqref{eq:pilot} with the step size \eqref{eq:pilot-gain} for the system \eqref{eq:model}--\eqref{eq:sign} satisfies
\begin{equation}\label{eq:pilot-moments}
 \E\|\tilde z_k\|^{2r}=O(k^{-r}),\ r=1,2,3,4,
\end{equation}
and
\begin{equation}\label{eq:pilot-as}
 \|\tilde z_k\|=O \left(\sqrt{\frac{\log k}{k}}\right), \text{a.s.}
\end{equation}
Moreover, with probability one, there exists a finite random integer $K$ such that
$$
 \beta_k=\beta_0\bigl(\lfloor B(\theta)\rfloor+1\bigr), \text{for all } k\ge K.
$$
\end{theorem}
\vspace{-1mm}
The proof of Theorem~\ref{thm:pilot-high} is given in
Appendix~\ref{app:thm:pilot-high}.

\begin{remark}
The first step improves upon the algorithm  in \cite{Li2025Recursive} by replacing the constant step size $\beta$ with an adaptive $\beta_k$ that requires no prior information about $\theta$.
For any $\beta_0>0$, Theorem~\ref{thm:pilot-high} establishes the almost sure convergence of $z_k$ to $\theta$ and the moment convergence rates in \eqref{eq:pilot-moments}.
\end{remark}

\subsection{Local gradient and information expansions}

The conditional mean and conditional second-moment matrix of the local gradient $g_k(\cdot)$ given in \eqref{eq:gradient} are first introduced:
\begin{equation*}
\bar g_k(\vartheta)\triangleq \E[g_k(\vartheta)| \Fcal_{k-1}],
\ 
B_k(\vartheta)\triangleq \E[g_k(\vartheta)g_k(\vartheta)^\top | \Fcal_{k-1}],
\end{equation*}
where the randomness of $g_k(\vartheta)$ and $g_k(z_{k-1})$ used later depends only on the current observation $s_k$ given $\mathcal{F}_{k-1}$.
The local features of the gradient and the information matrix around the true parameter are given below.
\begin{lemma}\label{lem:local}
Fix $r_0>0$. Under Assumptions \ref{ass:noise} and \ref{ass:input}, there exist constants $L_g,C_{g},L_I,L_B,C_B>0$, such that the following statements hold almost surely for all $k\ge1$.
\begin{enumerate}[label=\roman*)]
\item The gradient $ g_k(\vartheta)$ satisfies
\begin{equation*}
\norm{g_k(\vartheta)}\le C_g\bigl(1+\norm{\vartheta-\theta}\bigr), \ \forall \vartheta\in\R^n.
\end{equation*}
\vspace*{-4mm}
\label{lem:local:g-global}

\item 
The conditional mean $\bar g_k(\vartheta)$ admits
the following local expansion for all
$\|\vartheta-\theta\|\le r_0$:
\begin{equation*}
\begin{aligned}
\bar g_k(\vartheta)
&= -I_k(\vartheta)(\vartheta-\theta)
   + r_k(\vartheta),\\
\|r_k(\vartheta)\|
&\le L_g\|\vartheta-\theta\|^2.
\end{aligned}
\end{equation*}
Moreover, it satisfies the global bound
$$\|\bar g_k(\vartheta)\|\le
\frac{M^2}{\sigma^2}\|\vartheta-\theta\|,
\ \forall\vartheta\in\mathbb R^n.
$$
\vspace*{-4mm}
\label{lem:local:gbar} 

\item The information matrix function satisfies
\begin{equation*}
\norm{I_k(\vartheta)-I_k(\theta)}\le L_I\norm{\vartheta-\theta},\ \forall \vartheta\in\mathbb R^n.
\end{equation*}
\vspace*{-4mm}
\label{lem:local:I-lipschitz} 

\item The conditional second-moment matrix $B_k(\vartheta)$ satisfies
\begin{equation*}
\begin{aligned}
\norm{B_k(\vartheta)-I_k(\theta)}\le &\  L_B\norm{\vartheta-\theta},\ \forall \norm{\vartheta-\theta}\le r_0;\\
\norm{B_k(\vartheta)}\le &\ C_B\bigl(1+\norm{\vartheta-\theta}^2\bigr),\ \forall \vartheta\in\R^n.
\end{aligned}
\end{equation*}
\label{lem:local:eq:B}
\end{enumerate}
\end{lemma}
\vspace{-4mm}
The proof of Lemma \ref{lem:local} is given in Appendix \ref{app:lem:local}.

Based on the above local expansion, define the bias term $\omega_k$ associated with the first-step estimate and its cumulative sum $W_k$ by
\begin{equation}\label{def:omega&Wk}
W_k\triangleq \sum_{t=1}^k \omega_t,
\ 
\omega_k\triangleq \bar g_k(z_{k-1})+I_k(z_{k-1})(z_{k-1}-\theta).
\end{equation}

\begin{lemma}\label{lem:bias-accum}
Under Assumptions~\ref{ass:noise} and~\ref{ass:input}, for any $k>1$, $\omega_k$ and $W_k$ defined by \eqref{def:omega&Wk} satisfy
\vspace{-2mm}
\begin{equation*}
\norm{\omega_k}=  O\left(\norm{z_{k-1}-\theta}^2\right),
\end{equation*}
\vspace{-3mm}
and
\begin{equation*}
\E\!\norm{\omega_k}^r
=O(k^{-r}),\ 
\bigl(\E\!\norm{W_k}^r\bigr)^{\frac{1}{r}}
=O(\log k),\ r=2,4.
\end{equation*}
\end{lemma}

\vspace{-4mm}
The proof of Lemma \ref{lem:bias-accum} is given in Appendix \ref{app:lem:bias-accum}.

Define
\begin{equation}\label{def:eta_k&M_k}
\eta_k\triangleq g_k(z_{k-1})-\bar g_k(z_{k-1}),
\ 
\mathcal M_k\triangleq \sum_{t=1}^k \eta_t.
\end{equation}
Then, $\{\mathcal M_k,\Fcal_k\}$ is an $\R^n$-valued martingale.
For the subsequent analysis, define
\begin{equation}\label{def:H_k}
\mathcal H_k=\langle \mathcal M\rangle_k-J_k
\end{equation}
as the error between the predictable quadratic variation of $\mathcal M_k$ and $J_k$, where
$ \langle \mathcal M\rangle_k=\sum_{t=1}^k \E[\eta_t\eta_t^\top | \Fcal_{t-1}]$.

\begin{lemma}\label{lem:mart-approx}
Under Assumptions~\ref{ass:noise} and~\ref{ass:input}, $\mathcal H_k$ and
$\mathcal M_k$ defined in \eqref{def:H_k} and \eqref{def:eta_k&M_k} satisfy
\begin{enumerate}[label=\roman*)]
\item
$
\E\norm{\mathcal H_k}^{2r}=O(k^r),\ r=1,2.
$
\label{eq:Hk}

\item
$
\lim_{k\rightarrow \infty}\norm{J_k^{-\frac{1}{2}}\mathcal H_kJ_k^{-\frac{1}{2}}}=0,
\ \rm{a.s.}
$
\label{eq:bracket-relative-as}

\item
$
\E\|\mathcal M_k\|^{2r}=O(k^r),
\  r=1,2,3,4.
$
\label{eq:M-mom}

\end{enumerate}
\end{lemma}

The proof of Lemma \ref{lem:mart-approx} is given in Appendix \ref{app:lem:mart-approx}.

\subsection{Growth and tracking of the information matrices}
For sufficiently large $k$ such that $J_k$ is positive definite, define the normalized tracking error matrix
\begin{equation}\label{eq:A-def}
\mathcal A_k
\triangleq
J_k^{-\frac{1}{2}}(\widehat J_k-J_k)J_k^{-\frac{1}{2}},
\end{equation}
where $\widehat J_k$ is the estimated information matrix generated by \eqref{eq:Jhat}. 
This normalization removes the linear growth of $J_k$ and provides a scale-free measure of the approximation error.
The growth and tracking properties of the accumulated conditional information, its expectation, and its recursive approximation are provided in the following two lemmas.

\begin{lemma}\label{lem:J-growth}
Under Assumptions~\ref{ass:noise} and \ref{ass:input}, there exist constants $0<\underline\rho\le \overline\rho<\infty$, such that for all $k\ge 2N$,
\begin{equation*}
\frac{1}{2}\underline\rho \delta  k I
\leq
J_k
\leq
\overline\rho M^2 k I,\ \rm{a.s.}
\end{equation*}
The same bounds hold for $\mathcal J_k=\E[J_k]$.
Consequently,
\begin{equation*}
\|J_k^{-1}\| \!=\! O\!\left(k^{-1}\!\right),
\|J_k^{-\frac{1}{2}}\|\! =\! O\!\left(\! k^{-\frac{1}{2}}\! \right),
\|J_k^{\frac{1}{2}}\| \!=\! O\!\left(\!\sqrt{k}\right),{\rm a.s.}\!
\end{equation*}
The same orders hold for $\mathcal J_k$.
\end{lemma}

The proof of Lemma \ref{lem:J-growth} is given in Appendix \ref{app:lem:J-growth}.

\begin{lemma}\label{lem:J-track-mom}
Under Assumptions~\ref{ass:noise} and~\ref{ass:input}, $\mathcal A_k$ and $\widehat J_k$ satisfy
\begin{enumerate}[label=\roman*)]
\item
$
\E\|\widehat J_k-J_k\|^{2r} = O(k^r),\ r=1,2,3,4.
$
\label{eq:Jtrack-rth}

\item
$
\E\norm{\mathcal A_k}^{2r} = O\left(k^{-r}\right),\ r=2,3,4.
$

\label{eq:A-rth}

\item
$
\E\|\widehat J_k^{-1}\|^4 = O\left(k^{-4}\right).
$
\label{eq:Jinv-4}
\end{enumerate}
\end{lemma}

The proof of Lemma \ref{lem:J-track-mom} is given in Appendix \ref{app:lem:J-track-mom}.

\subsection{Asymptotic properties of the proposed algorithm}

With the preparatory results established above, the main asymptotic properties of the proposed algorithm \eqref{eq:algorithm} are derived, including the asymptotic normality, the asymptotic efficiency, and the almost sure convergence rate.

\begin{theorem}\label{thm:clt}
Under Assumptions~\ref{ass:noise} and~\ref{ass:input}, assume that
\begin{equation}\label{eq:info-normalization}
\mathcal J_k^{-\frac{1}{2}}J_k\mathcal J_k^{-\frac{1}{2}}\xrightarrow{p}I,
\end{equation}
where $\mathcal J_k=\mathbb E [J_k], J_k=\sum_{t=1}^k I_t(\theta)$ are defined in \eqref{eq:single-sample Fisher} and \eqref{eq:information-def}.
Then the estimator $\widehat\theta_k$ generated by \eqref{eq:algorithm} satisfies
\begin{equation}\label{eq:self-clt-delta}
\Delta_k^{-\frac{1}{2}}(\widehat\theta_k-\theta)\xrightarrow{d} \mathcal N(0,I), 
\end{equation}
where $\Delta_k=\mathcal J_k^{-1}$.
Thus, $\widehat\theta_k$ is asymptotically normal after
normalization by $\Delta_k^{-\frac{1}{2}}$.
\end{theorem}

\vspace{-5mm}
\begin{pf}
Let $\tau_k\triangleq \widehat J_k\tilde{\theta}_k$.
By \eqref{eq:Jhat} and \eqref{eq:thetahat}, we have
\begin{equation*}
\begin{aligned}
\tau_k=&\ 
\widehat J_k\tilde{\theta}_k \\
=&\ 
\widehat J_{k-1}\tilde{\theta}_{k-1} 
+  
I_k( z_{k-1} )\tilde{\theta}_{k-1}+ 
g_k ( z_{k-1})
 \\
&\ - 
I_k (z_{k-1}) (\widehat\theta_{k - 1}  -  z_{k-1}) \\
=&\ 
\tau_{k-1}+g_k(z_{k-1})+I_k(z_{k-1})(z_{k-1}-\theta)\\
=&\ \tau_{k-1}+\eta_k+\omega_k\\
=&\ \tau_0+\mathcal M_k+W_k,
\end{aligned}
\end{equation*}
where $\eta_k,\mathcal M_k,\omega_k$ and $W_k$ are defined in \eqref{def:omega&Wk} and \eqref{def:eta_k&M_k}.
Therefore,
\begin{equation*}
\widehat\theta_k-\theta
=
\widehat J_k^{-1}(\tau_0+\mathcal M_k+W_k).
\end{equation*}
In the following argument, $k$ is sufficiently large
so that $J_k$ is positive definite. Subtracting $J_k^{-1}\mathcal M_k$ from both sides gives
\begin{equation}\label{eq:r-decomp}
\begin{aligned}
\nu_k \triangleq &\ \widehat\theta_k-\theta -J_k^{-1}\mathcal M_k\\
=&\ 
(\widehat J_k^{-1}-J_k^{-1})\mathcal M_k+\widehat J_k^{-1}(\tau_0+W_k).
\end{aligned}
\end{equation}
We analyze the two terms on the right-hand side separately. 
Let
\begin{equation*}
\begin{aligned}
T_{1,k}\triangleq &\  (\widehat J_k^{-1}-J_k^{-1})\mathcal M_k,\\
T_{2,k}\triangleq &\ \widehat J_k^{-1}(\tau_0+W_k),\\
\Omega_k=&\  \{\norm{\mathcal A_k}\le \frac{1}{2}\},
\end{aligned}
\end{equation*}
where $\mathcal A_k$ is defined by \eqref{eq:A-def}.
On $\Omega_k$, we have
\begin{equation}\label{eq:hatJk-Jk_omega}
\begin{aligned}
\|\widehat J_k^{-1}-J_k^{-1}\|
&=
\|J_k^{-\frac{1}{2}}\bigl((I+\mathcal A_k)^{-1}-I\bigr)J_k^{-\frac{1}{2}}\| \\
&\le
\|J_k^{-1}\|\,\|(I+\mathcal A_k)^{-1}-I\| \\
&\le
2\|J_k^{-1}\|\,\|\mathcal A_k\|
=
O(k^{-1})\|\mathcal A_k\|.
\end{aligned}
\end{equation}
Then, by \ref{eq:A-rth} of Lemma~\ref{lem:J-track-mom} and \ref{eq:M-mom} of Lemma \ref{lem:mart-approx} and Cauchy-Schwarz inequality \cite{chow1997probability}, we get
\begin{equation*}
\begin{aligned}
\E\bigl[ \norm{T_{1,k}}^2 \mathbf 1_{\Omega_k} \bigr]
\le &\ 
O\left(k^{-2}\right)\bigl(\E\norm{\mathcal A_k}^4\bigr)^{\frac{1}{2}}\bigl(\E\norm{\mathcal M_k}^4 \bigr)^{\frac{1}{2}}
\\
=&\ O(k^{-2}).
\end{aligned}
\end{equation*}
On $\Omega_k^c$, since $\widehat J_k \geq \lambda I$ and $\norm{J_k^{-1}}=O(k^{-1})$, when $k$ is large enough, we have
\begin{equation}\label{eq:hatJk-Jk_omegac}
\|\widehat J_k^{-1}-J_k^{-1}\|
\le
\lambda^{-1}+\norm{J_k^{-1}}
\le 2\lambda^{-1}.
\end{equation}
Using H\"older's inequality \cite{williams1991probability}, \eqref{eq:hatJk-Jk_omegac}, \ref{eq:M-mom} of Lemma \ref{lem:mart-approx} and $
\Prob(\Omega_k^c) \le 2^8 \E\norm{\mathcal A_k}^8 = O\!\left(k^{-4}\right)
$, we get
$$
\begin{aligned}
\E\bigl[\norm{T_{1,k}}^2\mathbf 1_{\Omega_k^c}\bigr]
\le&\ 
O(1)\bigl(\E\norm{\mathcal M_k}^8\bigr)^{1/4}\Prob(\Omega_k^c)^{3/4}\\
=&\ 
O(k^{-2}).
\end{aligned}
$$
Hence,
\begin{equation}\label{eq:T1-bound}
\E\norm{T_{1,k}}^2=O(k^{-2}).
\end{equation}
Next, for $T_{2,k}$, using H\"older's inequality and Lemma~\ref{lem:bias-accum}, \ref{eq:Jinv-4} of Lemma~\ref{lem:J-track-mom}, we obtain 
\begin{equation}\label{eq:T2-bound}
\begin{aligned}
&\ \E\!\norm{T_{2,k}}^2\\
\leq &\  2\norm{\tau_0}^2 \E \norm{ \widehat J_k^{-1}}^2+2\E \norm{\widehat J_k^{-1}W_k }^2\\
\le&\ 
2\norm{\tau_0}^2\bigl(\E\norm{\widehat J_k^{-1}}^4\bigr)^{\frac{1}{2}}
+
2\bigl(\E\norm{\widehat J_k^{-1}}^4\bigr)^{\frac{1}{2}}\bigl(\E\norm{W_k}^4\bigr)^{\frac{1}{2}}\\
=&\ O\left(k^{-2}\right)+O\left(k^{-2} \log^2 k\right)\\
=&\ O\left(k^{-2} \log^2 k\right).
\end{aligned}
\end{equation}
Combining \eqref{eq:r-decomp}, \eqref{eq:T1-bound}, and \eqref{eq:T2-bound} yields
\begin{equation}\label{eq:r-L2}
\E\|\nu_k\|^2=
O\left(k^{-2} \log^2 k\right).
\end{equation}
The representation
\begin{equation}\label{eq:alr}
\widehat\theta_k-\theta=J_k^{-1}\mathcal M_k+\nu_k
\end{equation}
and the remainder estimate \eqref{eq:r-L2} have been obtained.

We next apply the martingale central limit theorem with the deterministic normalization $\mathcal J_k^{-\frac{1}{2}}$. 
Fix $a\in\R^n$ and define
$$
X_{k,t}=a^\top\mathcal J_k^{-\frac{1}{2}}\eta_t, 1\le t\le k.
$$
For each $k$, $\{X_{k,t},\mathcal F_t\}_{t=1}^k$ is a
martingale difference sequence, and these sequences form a
triangular array.
By \ref{eq:Hk} of Lemma~\ref{lem:mart-approx} and Lemma~\ref{lem:J-growth}, we have
\begin{equation*}
\E\|\mathcal J_k^{-\frac{1}{2}}\mathcal H_k\mathcal J_k^{-\frac{1}{2}}\|^2
\le O(k^{-2})\E\|\mathcal H_k\|^2=O(k^{-1}).
\end{equation*}
Consequently, \eqref{def:H_k} and \eqref{eq:info-normalization} imply
\begin{equation*}
\sum_{t=1}^k\E[X_{k,t}^2 | \Fcal_{t-1}]
=a^\top\mathcal J_k^{-\frac{1}{2}}(J_k+\mathcal H_k)\mathcal J_k^{-\frac{1}{2}}a
\xrightarrow{p}\|a\|^2.
\end{equation*}
The bound $\sup_{t\ge1}\E\|\eta_t\|^4<\infty$, established in the proof of Lemma~\ref{lem:mart-approx}, also gives
\begin{equation*}
\begin{aligned}
\E\!\left[\sum_{t=1}^k
\E\!\left[X_{k,t}^2\mathbf1_{\{|X_{k,t}|>\varepsilon\}}| \Fcal_{t-1}\right]\right]
\le & \varepsilon^{-2}\sum_{t=1}^k\E|X_{k,t}|^4\\
=& O(k^{-1}) \rightarrow 0.
\end{aligned}
\end{equation*}
Thus, the conditional Lindeberg condition holds in probability. The martingale central limit theorem \cite[Theorem 3.2]{hall1980martingale} and the Cram\'{e}r--Wold device \cite{van1998asymptotic} yield
\begin{equation}\label{eq:M-CLT}
\mathcal J_k^{-\frac{1}{2}}\mathcal M_k\xrightarrow{d}\mathcal N(0,I).
\end{equation}
Finally, \eqref{eq:alr} gives
\begin{equation*}
\mathcal J_k^{\frac{1}{2}}(\widehat\theta_k-\theta)
=\bigl(\mathcal J_k^{\frac{1}{2}}J_k^{-1}\mathcal J_k^{\frac{1}{2}}\bigr)
\mathcal J_k^{-\frac{1}{2}}\mathcal M_k+\mathcal J_k^{\frac{1}{2}}\nu_k.
\end{equation*}
By Lemma~\ref{lem:J-growth} and \eqref{eq:r-L2},
\begin{equation*}
\E\|\mathcal J_k^{\frac{1}{2}}\nu_k\|^2
\le\|\mathcal J_k^{\frac{1}{2}}\|^2\E\|\nu_k\|^2
=O(k^{-1}\log^2 k)\rightarrow0.
\end{equation*}
By \eqref{eq:info-normalization} and continuity of matrix
inversion at $I$,
\[
\mathcal J_k^{\frac12}J_k^{-1}\mathcal J_k^{\frac12}
=
\left(
\mathcal J_k^{-\frac12}J_k\mathcal J_k^{-\frac12}
\right)^{-1}
\xrightarrow{p}I.
\]
Since $\Delta_k^{-\frac12}=\mathcal J_k^{\frac12}$, Slutsky's lemma \cite{van1998asymptotic}, together with \eqref{eq:M-CLT}, the preceding matrix convergence, and the convergence of the normalized remainder to zero, proves \eqref{eq:self-clt-delta}.
\end{pf}

\begin{remark}\label{rem:information-condition}
Condition \eqref{eq:info-normalization} requires the
accumulated conditional information to concentrate around
its expectation after normalization.
An equivalent information normalization condition is used
in \cite[Theorem~3.2 and Remark~3.4]{Zhang2025Asymptotically} to establish asymptotic
normality with saturated observations.
A related condition requiring the random regressor Gram matrix
to admit a deterministic normalization was used to establish
asymptotic normality of least-squares estimates in
\cite{LaiWei1982LeastSquares}.
For deterministic regressors, $J_k=\mathcal J_k$, so
\eqref{eq:info-normalization} holds automatically.
\end{remark}

\begin{theorem}\label{thm:crlb}
Under Assumptions~\ref{ass:noise} and~\ref{ass:input}, assume that the information convergence condition \eqref{eq:info-normalization} holds. Then the estimator $\widehat\theta_k$ generated by \eqref{eq:algorithm} satisfies
\begin{equation}\label{eq:MSE-delta}
\E\!\left[
(\widehat\theta_k-\theta)(\widehat\theta_k-\theta)^\top
\right]
=\Delta_k+o(k^{-1}).
\end{equation}
Consequently, the estimator $\widehat\theta_k$ is
asymptotically efficient.
\end{theorem}
\begin{pf}
By Lemma~\ref{lem:J-growth},
\begin{equation}\label{eq:info-uniform-bounds}
\|J_k\|+\|\mathcal J_k\|=O(k),\ 
\|J_k^{-1}\|+\|\mathcal J_k^{-1}\|=O(k^{-1}),\ \rm{a.s.}
\end{equation}
Consequently,
\[
\left\|
\mathcal J_k^{-\frac{1}{2}}J_k\mathcal J_k^{-\frac{1}{2}}-I
\right\|
\le
\|\mathcal J_k^{-1}\|\,\|J_k\|+1
=O(1).
\]
Together with \eqref{eq:info-normalization}, this
deterministic uniform bound implies
\[
\E\left\|
\mathcal J_k^{-\frac{1}{2}}J_k\mathcal J_k^{-\frac{1}{2}}-I
\right\|^2=o(1).
\]
Since $ J_k-\mathcal J_k = \mathcal J_k^{\frac{1}{2}} \left(
\mathcal J_k^{-\frac{1}{2}}J_k\mathcal J_k^{-\frac{1}{2}}-I \right) \mathcal J_k^{\frac{1}{2}}$,
we obtain
\begin{equation}\label{eq:info-L2-small}
\begin{aligned}
\E\|J_k \!-\! \mathcal J_k\|^2
\!\le\!
\|\mathcal J_k\|^2
\E\left\|
\mathcal J_k^{-\frac{1}{2}}J_k\mathcal J_k^{-\frac{1}{2}}\!-\!I
\right\|^2=o(k^2).
\end{aligned}
\end{equation}
The matrix inverse identity $ J_k^{-1}-\mathcal J_k^{-1} = -J_k^{-1}(J_k-\mathcal J_k)\mathcal J_k^{-1} $
and \eqref{eq:info-uniform-bounds} give
\begin{equation}\label{eq:inverse-difference-bound}
\begin{aligned}
\|J_k^{-1}-\mathcal J_k^{-1}\|
&\le
\|J_k^{-1}\|\,
\|J_k-\mathcal J_k\|\,
\|\mathcal J_k^{-1}\|\\
&=
O(k^{-2})\|J_k-\mathcal J_k\|.
\end{aligned}
\end{equation}
By adding and subtracting
$\mathcal J_k^{-1}\mathcal M_k\mathcal M_k^\top J_k^{-1}$,
and using the Cauchy-Schwarz inequality and
Lemma~\ref{lem:mart-approx}, we have
\begin{equation}\label{eq:information-second-moment-comparison}
\begin{aligned}
&\left\|
\E\!\left[
J_k^{-1}\mathcal M_k\mathcal M_k^\top J_k^{-1}
\right]
-
\mathcal J_k^{-1}
\E[\mathcal M_k\mathcal M_k^\top]
\mathcal J_k^{-1}
\right\|\\
\le &\ 
\E\!\left[
\|J_k^{-1}-\mathcal J_k^{-1}\|
\bigl(\|J_k^{-1}\|+\|\mathcal J_k^{-1}\|\bigr)
\|\mathcal M_k\|^2
\right]\\
\le &\ 
O(k^{-3})
\bigl(\E\|J_k-\mathcal J_k\|^2\bigr)^{\frac{1}{2}}
\bigl(\E\|\mathcal M_k\|^4\bigr)^{\frac{1}{2}}\\
= &\ 
O(k^{-2})
\bigl(\E\|J_k-\mathcal J_k\|^2\bigr)^{\frac{1}{2}}.
\end{aligned}
\end{equation}
Since $\mathcal M_k$ is a square-integrable martingale
starting from zero, \eqref{def:H_k} yields
$
\E[\mathcal M_k\mathcal M_k^\top]
=
\E\langle\mathcal M\rangle_k
=
\mathcal J_k+\E\mathcal H_k$.

Moreover, Lemma~\ref{lem:mart-approx} gives $
\|\E\mathcal H_k\|
\le
\bigl(\E\|\mathcal H_k\|^2\bigr)^{\frac{1}{2}}
=
O(k^{\frac{1}{2}})$.
Therefore,
\begin{equation}\label{eq:deterministic-leading-moment}
\begin{aligned}
&\ \mathcal J_k^{-1}
\E[\mathcal M_k\mathcal M_k^\top]
\mathcal J_k^{-1}\\
=&\ 
\mathcal J_k^{-1}
+
\mathcal J_k^{-1}(\E\mathcal H_k)\mathcal J_k^{-1}\\
=&\ 
\Delta_k+O(k^{-\frac{3}{2}}).
\end{aligned}
\end{equation}
Next, by \eqref{eq:alr} and \eqref{eq:r-L2},
\[
\tilde\theta_k=J_k^{-1}\mathcal M_k+\nu_k,
\ 
\E\|\nu_k\|^2=O(k^{-2}\log^2 k).
\]
Lemma~\ref{lem:J-growth} and Lemma~\ref{lem:mart-approx}
also imply
\[
\E\|J_k^{-1}\mathcal M_k\|^2
\le
O(k^{-2})\E\|\mathcal M_k\|^2
=
O(k^{-1}).
\]
It follows from the Cauchy-Schwarz inequality that
\begin{equation}\label{eq:remainder-cross-moment}
\begin{aligned}
&\ \left\|
\E[\tilde\theta_k\tilde\theta_k^\top]
-
\E\!\left[
J_k^{-1}\mathcal M_k\mathcal M_k^\top J_k^{-1}
\right]
\right\|\\
\le &\ 
2\bigl(\E\|J_k^{-1}\mathcal M_k\|^2\bigr)^{\frac{1}{2}}
 \bigl(\E\|\nu_k\|^2\bigr)^{\frac{1}{2}}
+\E\|\nu_k\|^2\\
=&\ 
O(k^{-\frac{3}{2}}\log k)+O(k^{-2}\log^2 k)\\
=&\ 
O(k^{-\frac{3}{2}}\log k).
\end{aligned}
\end{equation}
Combining
\eqref{eq:information-second-moment-comparison},
\eqref{eq:deterministic-leading-moment} and
\eqref{eq:remainder-cross-moment}, we obtain
\begin{equation}\label{eq:mse-general-bound}
\begin{aligned}
\!\left\|
\E[\tilde\theta_k\tilde\theta_k^\top]\!-\!\Delta_k
\right\|
\!\le\!
O(k^{-2})
\bigl(\E\|J_k \!-\! \mathcal J_k\|^2\bigr)^{\frac{1}{2}}
\!+\!
O(k^{-\frac{3}{2}}\!\log k).\!
\end{aligned}
\end{equation}
Substituting \eqref{eq:info-L2-small} into this bound
gives 
$$ \E[\tilde\theta_k\tilde\theta_k^\top]
=\Delta_k+o(k^{-1}),$$
which proves \eqref{eq:MSE-delta}.

Finally, since $\E\mathcal M_k=0$,
\[
\E\tilde\theta_k
=
\E\!\left[
(J_k^{-1}-\mathcal J_k^{-1})\mathcal M_k
\right]
+\E\nu_k.
\]
By \eqref{eq:inverse-difference-bound},
\eqref{eq:r-L2}, and Lemma~\ref{lem:mart-approx},
\begin{equation}\label{eq:bias-general-bound}
\begin{aligned}
&\ \|\E\tilde\theta_k\|\\
\le &\ 
O(k^{-2})
\bigl(\E\|J_k-\mathcal J_k\|^2\bigr)^{\frac{1}{2}}
\bigl(\E\|\mathcal M_k\|^2\bigr)^{\frac{1}{2}}
+
\bigl(\E\|\nu_k\|^2\bigr)^{\frac{1}{2}}\\
\le &\ 
O(k^{-\frac{3}{2}})
\bigl(\E\|J_k-\mathcal J_k\|^2\bigr)^{\frac{1}{2}}
+
O(k^{-1}\log k)
\\
=&\  o(k^{-\frac{1}{2}}).
\end{aligned}
\end{equation}
Thus, $
\operatorname{Cov}(\widehat\theta_k)=
\E[\tilde\theta_k\tilde\theta_k^\top]-
(\E\tilde\theta_k)(\E\tilde\theta_k)^\top=
\Delta_k+o(k^{-1})$,
which establishes the asymptotic efficiency of the estimator.
\end{pf}

The following corollary gives a refinement of Theorem~\ref{thm:crlb}.

\begin{corollary}\label{cor:efficiency-rate}
Under Assumptions~\ref{ass:noise} and~\ref{ass:input}, assume that
\begin{equation}\label{eq:info-second-moment}
\E\|J_k-\mathcal J_k\|^2=O(k).
\end{equation}
Then, the estimator $\widehat\theta_k$ generated by \eqref{eq:algorithm} satisfies
\begin{equation}\label{eq:MSE-delta-rate}
\E\!\left[(\widehat\theta_k-\theta)(\widehat\theta_k-\theta)^\top\right]
=\Delta_k+O(k^{-\frac{3}{2}}\log k).
\end{equation}
Moreover, $\|\E[\widehat\theta_k-\theta]\|=O(k^{-1}\log k)$, and
\begin{equation}\label{eq:covariance-rate}
\operatorname{Cov}_\theta(\widehat\theta_k)
=\Delta_k+O(k^{-\frac{3}{2}}\log k).
\end{equation}
\end{corollary}

\begin{pf}
Lemma~\ref{lem:J-growth} and \eqref{eq:info-second-moment}
give
\[
\E\left\|
\mathcal J_k^{-\frac{1}{2}}J_k\mathcal J_k^{-\frac{1}{2}}-I
\right\|^2
\le
O(k^{-2})\E\|J_k-\mathcal J_k\|^2
=
O(k^{-1}).
\]
Hence, \eqref{eq:info-normalization} holds and the
conditions of Theorem~\ref{thm:crlb} are satisfied.

Substituting \eqref{eq:info-second-moment} into
\eqref{eq:mse-general-bound} yields
\eqref{eq:MSE-delta-rate}.
Similarly, \eqref{eq:bias-general-bound} gives $\|\E\tilde\theta_k\|=O(k^{-1}\log k)$. Therefore,
$$
\|(\E\tilde\theta_k)(\E\tilde\theta_k)^\top\|
=O(k^{-2}\log^2 k)
=o(k^{-\frac{3}{2}}\log k),$$
which proves \eqref{eq:covariance-rate}.
\end{pf}

\begin{remark}\label{rem:second-moment-condition}
Condition \eqref{eq:info-second-moment} requires the root-mean-square fluctuation of $J_k$ around its expectation to be $O(\sqrt{k})$. It holds automatically for deterministic regressors.
Condition in \cite[Assumption~3.1]{Zhang2025Asymptotically} with $r=1$ implies
\eqref{eq:info-second-moment} under bounded regressors.
For temporally dependent random regressors, \cite[Remark~3.6]{Zhang2025Asymptotically} discusses bounded $\varphi$-mixing processes with summable mixing coefficients and bounded stationary $\alpha$-mixing processes satisfying suitable mixing rate conditions.
These provide classes of dependent inputs for which the required information fluctuation bound can hold.
\end{remark}

\begin{remark}
Under the conditions of Corollary~\ref{cor:efficiency-rate},
$\|\Delta_k^{-1/2}\operatorname{Cov}_\theta(\widehat\theta_k)
\Delta_k^{-1/2}-I\|=O(k^{-1/2}\log k)$, which quantifies the relative accuracy with which the estimator approaches the CRLB.
\end{remark}

\begin{theorem}\label{thm:as-rate}
Under Assumptions~\ref{ass:noise} and~\ref{ass:input}, the estimator $\widehat\theta_k$ generated by \eqref{eq:algorithm} has the following almost sure convergence rate,
\begin{equation}\label{eq:euclid-rate-as}
\norm{\widehat\theta_k-\theta}
=
O\!\left(\sqrt{\frac{\log\log k}{k}}\right),\ \rm{a.s.}
\end{equation}
\end{theorem}


\begin{pf}
By \eqref{eq:r-decomp}, the remainder $\nu_k$ satisfies
\begin{equation}\label{eq:as-rate-start}
\nu_k
=
(\widehat J_k^{-1}-J_k^{-1})\mathcal M_k
+
\widehat J_k^{-1}(\tau_0+W_k).
\end{equation}
Hence, it suffices to estimate the two terms on the right-hand side separately.

First, combining Theorem~\ref{thm:pilot-high} with Lemma~\ref{lem:bias-accum}, we obtain
\begin{equation*}
\norm{\omega_k}
=
O\left(\frac{\log k}{k}\right),\ \rm{a.s.}
\end{equation*}
Therefore,
\begin{equation}\label{eq:W-as-rate}
\norm{W_k}
\!\le\!
\sum_{t=1}^k \norm{\omega_t}
\!=\!
O\!\left(\!\sum_{t=1}^k \frac{\log t}{t}\!\right)
\!=\!
O\bigl(\log^2 k\bigr), \rm{a.s.}
\end{equation}

For any $\varepsilon>0$, by \ref{eq:A-rth} of Lemma~\ref{lem:J-track-mom}, we get
\begin{equation*}
\sum_{k=1}^{\infty}\Prob\!\left(\norm{\mathcal A_k}>\varepsilon\right)
\le
\varepsilon^{-4}\sum_{k=1}^{\infty}\E\norm{\mathcal A_k}^4
<
\infty.
\end{equation*}

Hence, by the Borel-Cantelli lemma \cite{chow1997probability}, 
$ \lim_{k\rightarrow \infty}\!\norm{\mathcal A_k}\!=\!0$, a.s. 
In particular, for all sufficiently large $k$, we have $\norm{\mathcal A_k}\le \frac{1}{2}, \rm{a.s.}$, and
\begin{equation*}
\!\|\widehat J_k^{-1}\|\!=\!\|J_k^{-\frac{1}{2}}(I+\mathcal A_k)^{-1}J_k^{-\frac{1}{2}}\|\le 2\|J_k^{-1}\|\!=\!O\left(k^{-1}\right), \rm{a.s.}
\end{equation*}

Similarly, using \eqref{eq:hatJk-Jk_omega}, we get
\begin{equation*}
\norm{\widehat J_k^{-1}-J_k^{-1}}
\le
2\norm{J_k^{-1}}\norm{\mathcal A_k}
=
o \left(k^{-1}\right)
,\ \rm{a.s.}
\end{equation*}

We next estimate $\mathcal M_k$. Since $z_k$ converges to $\theta$ almost surely by Theorem~\ref{thm:pilot-high}, the sequence $\{z_k\}$ is almost surely bounded. Together with Lemma \ref{lem:local}, it implies
\begin{equation*}
\sup_{t\ge1}\norm{\eta_t}=\sup_{t\ge1}\norm{ g_t(z_{t-1})-\bar g_t(z_{t-1})}<\infty
,\ \rm{a.s.}
\end{equation*}
For each $i\in\{1,\dots,n\}$, let $\mathcal M_{k,i}\triangleq e_i^\top \mathcal M_k$, where $e_i\in\R^n$ is the vector whose $i$th element is $1$ and all other elements are $0$.
Then, $\{\mathcal M_{k,i},\Fcal_k\}$ is a martingale with almost surely bounded increments. A deterministic increment bound is obtained by stopping when $\|z_k-\theta\|$ first exceeds a fixed level; since $\sup_k\|z_k-\theta\|<\infty$ almost surely, letting this level increase covers almost every sample path. Moreover, by Lemma~\ref{lem:mart-approx}, we have
\begin{equation*}
\langle \mathcal M_i\rangle_k
=
e_i^\top \langle \mathcal M\rangle_k e_i
=
e_i^\top J_k^{\frac{1}{2}}
\Bigl(I+J_k^{-\frac{1}{2}}\mathcal H_kJ_k^{-\frac{1}{2}}\Bigr)
J_k^{\frac{1}{2}}e_i .
\end{equation*}
By Lemma~\ref{lem:mart-approx} and Lemma~\ref{lem:J-growth},
there exist constants $0<\underline S<\overline S<\infty$ such that, for all sufficiently large $k$,
\begin{equation*}
\underline{S} k\le \langle S_i\rangle_k\le \overline{S} k,\ \rm{a.s.}
\end{equation*}
Therefore, by the law of the iterated logarithm for real-valued martingales with bounded increments \cite[Corollary 4.1]{hall1980martingale},
\begin{equation*}
|\mathcal M_{k,i}|
=
O \bigl(\sqrt{k\log\log k}\bigr),
\ \rm{a.s.},
\  i=1,\dots,n,
\end{equation*}
which shows that
\begin{equation}\label{eq:M-as-rate}
\norm{\mathcal M_k}
=
O \bigl(\sqrt{k\log\log k}\bigr),
\ \rm{a.s.}
\end{equation}

Substituting \eqref{eq:W-as-rate}-\eqref{eq:M-as-rate} into \eqref{eq:as-rate-start}, we get
\begin{equation}\label{eq:nu-as-rate}
\begin{aligned}
\norm{\nu_k}
\le\;&
\norm{\widehat J_k^{-1}-J_k^{-1}}\norm{\mathcal M_k}
+
\norm{\widehat J_k^{-1}}\bigl(\norm{\tau_0}+\norm{W_k}\bigr)
\\
=\;&
o \left(k^{-1}\right)\,
O \bigl(\sqrt{k\log\log k}\bigr)
+
O \left(k^{-1}\right)\,
O \bigl(\log^2 k\bigr)
\\
=\;&
o\left(\sqrt{\frac{\log\log k}{k}}\right),
\ \rm{a.s.}
\end{aligned}
\end{equation}

Finally, using Lemma~\ref{lem:J-growth}, \eqref{eq:r-decomp}, \eqref{eq:M-as-rate} and \eqref{eq:nu-as-rate}, we obtain
\begin{equation*}
\begin{aligned}
\norm{\widehat\theta_k-\theta}
\le\;&
\norm{J_k^{-1}}\norm{\mathcal M_k}
+
\norm{\nu_k}
\\
=\;&
O \left(k^{-1}\right)\,
O \bigl(\sqrt{k\log\log k}\bigr)
\!+\!
o \left(\sqrt{\frac{\log\log k}{k}}\right)
\\
=\;&
O \left(\sqrt{\frac{\log\log k}{k}}\right),\ \rm{a.s.}
\end{aligned}
\end{equation*}

The proof is completed.
\end{pf}

\begin{remark}
The rate in \eqref{eq:euclid-rate-as} reflects the
law-of-the-iterated-logarithm scale of the leading martingale term together with the linear growth of the accumulated information.
It agrees with the almost sure convergence rate established
in \cite{Ke2024RI}.
\end{remark}

\section{Simulations}\label{sec5}
In this section, a numerical example is presented to illustrate the asymptotic properties of the proposed algorithm \eqref{eq:algorithm}.

Consider the third-order FIR system \eqref{eq:model}--\eqref{eq:sign} with $\theta=(0.2,-0.5,0.7)^\top$, $C=0$, and $\sigma=1$.
The input depends on past binary observations $s_k$, and no prior bound on $\|\theta\|$ is available to the estimator. 
The regressor is given by $ \phi_k=(u_{k+2},u_{k+1},u_k)^\top$,
where the input sequence $\{u_k\}$ is generated by
\[
u_k=
\begin{cases}
-0.4+0.03s_{k-3}, & k=4i,\ i=1,2,\ldots,\\
\phantom{-}0.4+0.03s_{k-3}, & \text{otherwise},
\end{cases}
\]
with $s_{-2}=s_{-1}=s_0=1$.
Since $\phi_k$ depends only on past binary observations,
it is $\Fcal_{k-1}$-measurable.
The regressors satisfy $\|\phi_k\|\le M=0.43\sqrt{3}$.
Each window of four consecutive regressors is determined by the starting phase modulo four and six binary observations. 
Enumerating the four phases and all $2^6$ sign patterns gives
\[
  \lambda_{\min}\!\left(\frac14\sum_{j=1}^{4}
       \phi_{k+j}\phi_{k+j}^{\top}\right)\ge 0.1267.
\]
We thus take $N=4$ and $\delta=0.125$ in Assumption~\ref{ass:input}.

We next verify the information conditions \eqref{eq:info-normalization} and
\eqref{eq:info-second-moment}.
Notice that the random part of $\phi_k$ depends only on the three most recent binary observations $s_{k-1},s_{k-2},s_{k-3}$.
Since $\|\phi_k\|\le M$ and $C=0$, whenever $|d_k|>M\|\theta\|$, the binary observation $s_k$ is determined entirely by the noise $d_k$, regardless of the past observations.
If this occurs at three consecutive time instants, the subsequent regressors no longer depend on the observations preceding these three instants.
For any $i<j$, consider another realization obtained by
replacing $s_{i-3},s_{i-2},s_{i-1}$ with $1$ and using
the same noise sequence from time $i$ onward.
The resulting information matrix at time $j$ is independent
of $I_i(\theta)$.
By the independence of the noises, the probability that
it differs from $I_j(\theta)$ is bounded above by
$$
\left(1-[2F(-M\|\theta\|)]^3\right)^{\lfloor(j-i)/3\rfloor}.
$$
Since $I_k(\theta)$ is uniformly bounded, the covariances
between the entries of $I_i(\theta)$ and $I_j(\theta)$
therefore decay geometrically with $j-i$.
Summing these covariances yields
$$
\E\|J_k-\mathcal J_k\|^2=O(k).
$$
Hence, \eqref{eq:info-second-moment} holds, which further
implies \eqref{eq:info-normalization} by
Lemma~\ref{lem:J-growth}.
Therefore, all the conditions of the main theorems and
Corollary~\ref{cor:efficiency-rate} are satisfied.

For the numerical evaluation of the CRLB, the unconditional Fisher information matrix $\mathcal J_k=\E[J_k]$ is computed by recursively updating the probabilities of the eight states, and $\Delta_k=\mathcal J_k^{-1}$ is obtained for $k\geq4$.
The total simulation length is set to $K=10000$. The initial values are chosen as
$z_0=\widehat\theta_0=[0,0,0]^\top,\widehat J_0=I $, and $\beta_0=6$ in \eqref{eq:pilot-gain}.

\subsection{Asymptotic normality}
To illustrate Theorem~\ref{thm:clt}, we perform $1000$ independent Monte Carlo runs and collect the normalized errors $\mathcal J_K^{\frac{1}{2}}(\widehat\theta_K-\theta)$, where $\mathcal J_K$ is the deterministic Fisher information matrix evaluated at the true parameter.

\begin{figure}[!htb]
\centering
\includegraphics[width=\linewidth]{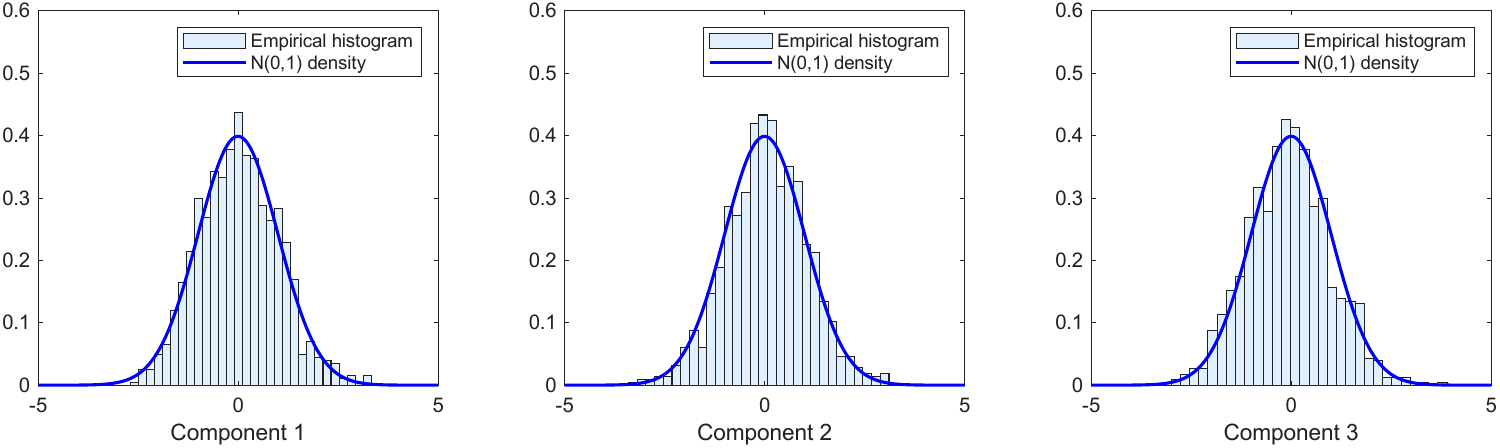}
\caption{Empirical histograms of the three components of
$\mathcal J_K^{\frac12}(\widehat\theta_K-\theta)$, together with the standard normal density.}
\label{fig:clt}
\end{figure}

Fig.~\ref{fig:clt} displays the empirical histograms of the three components of $\mathcal J_K^{\frac{1}{2}}(\widehat\theta_K-\theta)$ together with the standard normal density.
It can be seen that the empirical distributions are well aligned with the standard normal law, which is consistent with the asymptotic normality result in Theorem~\ref{thm:clt}.

\subsection{Asymptotic efficiency}

Next, we compare the mean-square errors of the proposed estimator and the first-step estimator $z_k$ in \eqref{eq:pilot} with the theoretical CRLB.
The mean-square errors are estimated from $1000$ independent Monte Carlo runs.

\begin{figure}[!htb]
\centering
\includegraphics[width=0.9\linewidth]{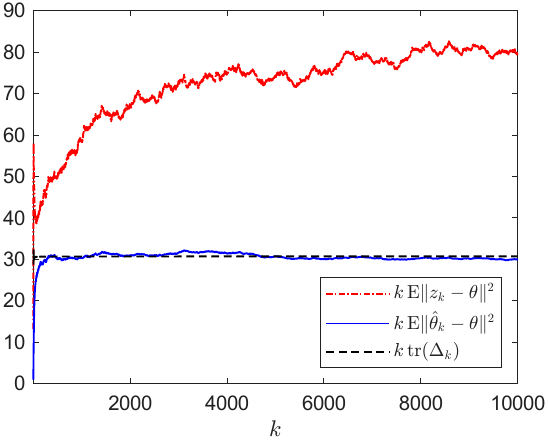}
\caption{Scaled MSEs $k \,\mathbb E\|z_k-\theta\|^2$ and
$k \,\mathbb E\|\widehat\theta_k-\theta\|^2$
versus the scaled CRLB $k\,\operatorname{tr}(\Delta_k)$.}
\label{fig:crlb}
\end{figure}

As shown in Fig.~\ref{fig:crlb}, the curve corresponding to the proposed estimator approaches the scaled CRLB, whereas that of the first-step recursion remains visibly above it.
This is in agreement with Theorem~\ref{thm:crlb} and clearly illustrates the efficiency improvement achieved by the correction step.

\subsection{Almost sure convergence and rate}

\begin{figure}[!htb]
\centering
\includegraphics[width=0.9\linewidth]{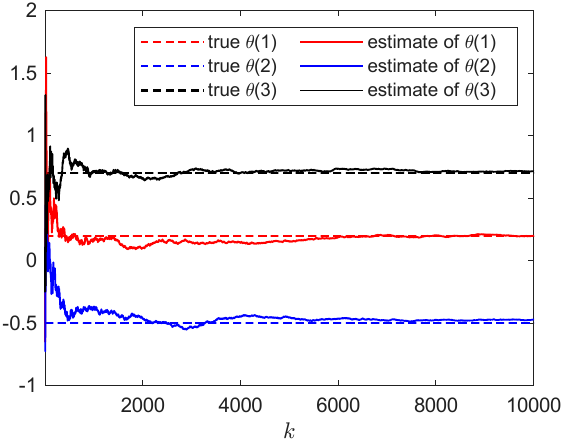}
\caption{Convergence of the proposed algorithm.}
\label{fig:traj}
\end{figure}

To illustrate the almost sure convergence behavior, Fig.~\ref{fig:traj} presents a single sample path of the recursive estimator $\widehat\theta_k$ together with the true parameter values. 
It can be seen that all three components converge to the corresponding true values $[0.2,-0.5,0.7]^\top$, which is consistent with Theorem~\ref{thm:as-rate}.

\begin{figure}[!htb]
\centering
\includegraphics[width=0.9\linewidth]{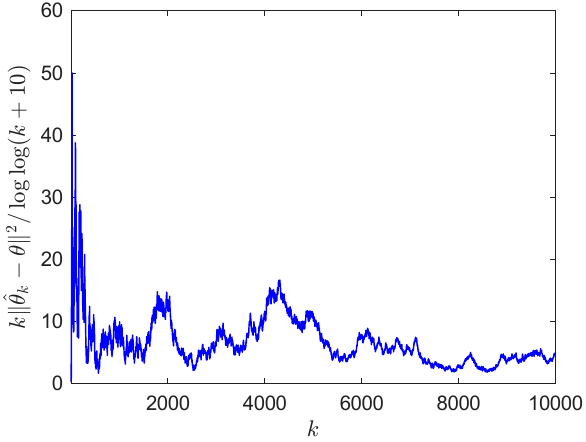}
\caption{Trajectory of $k\|\widehat\theta_k-\theta \|^2 /\log\log (k+10)$.}
\label{fig:asrate}
\end{figure}

Finally, Fig.~\ref{fig:asrate} plots the trajectory of $\dfrac{k\|\widehat\theta_k-\theta \|^2}{\log\log (k+10)}$, in order to provide a numerical illustration of the almost sure convergence rate in Theorem~\ref{thm:as-rate}. The shift $k+10$ is introduced only to avoid the numerical singularity of $\log\log k$ for small $k$. The plotted trajectory remains numerically bounded, which is consistent with the predicted rate.

\begin{remark}
The above example illustrates the broader applicability of the proposed algorithm, which achieves asymptotic efficiency with feedback-dependent regressors without requiring any prior bound on the unknown parameter.
In contrast, the asymptotic efficiency results established in \cite{Wang2024Asymptotically,Han2025RP} do not directly extend to the stochastic regressors considered here.
Moreover, the algorithm in \cite{Wang2024Asymptotically} requires a known bounded convex set containing $\theta$ for its weighted projection, while the algorithm in \cite{Han2025RP} relies on a known upper bound on $\|\theta\|$ to determine its cut-off level.
Although the algorithm in \cite{Zhang2025Asymptotically} accommodates stochastic feedback, it still requires a known compact convex set containing $\theta$ for both step-size selection and weighted projection.
\end{remark}

\section{Concluding Remarks}\label{sec6}

This paper studies the asymptotically efficient recursive identification problem for systems with binary-valued observations under bounded persistent excitations.
Unlike existing asymptotically efficient algorithms \cite{zhang2021asymptotically,Wang2024Asymptotically,Zhang2025Asymptotically,Han2025RP} that rely on a known bounded set containing the true parameter, the proposed projection-free algorithm achieves asymptotic efficiency without requiring any prior knowledge of parameter bound.
Specifically, the first step improves upon the algorithm in \cite{Li2025Recursive} by introducing an adaptive step size scheme, while the second step employs an information-based correction to compensate for the estimation error from the first step and achieve asymptotic efficiency.
Under some mild conditions, the proposed estimator attains the CRLB asymptotically, avoiding the additional restrictive noise-density condition required in \cite[Theorem~4.1]{Wang2024Asymptotically} and the time-varying matrix-weighted projection used in \cite{Wang2024Asymptotically,zhang2021asymptotically,Zhang2025Asymptotically}.

The fundamental contributions of this work lie in both the algorithm design and the analysis framework. 
For information-based recursive algorithms
\cite{Wang2024Asymptotically,Zhang2025Asymptotically}, The lack of prior information and the removal of projection make it difficult to control the estimation error and the recursively updated matrix gain jointly.
To overcome this difficulty, a cumulative analysis based on the information-weighted estimation error is proposed.
Separate bounds on the accumulated terms and the information-matrix error are then combined to establish asymptotic normality and asymptotic efficiency without imposing the additional noise-density condition used in stepwise analysis \cite{Wang2024Asymptotically}.
The covariance remainder is $o(k^{-1})$, and a second-moment bound on information fluctuations sharpens it to $O(k^{-\frac{3}{2}}\log k)$. The almost sure convergence rate $O(\sqrt{(\log\log k)/k})$, which is of the same order as that in \cite{Ke2024RI}, is also established.
These results show that the proposed projection-free recursive algorithm achieves wide applicability, low computational complexity and asymptotic efficiency in a unified framework.

Beyond quantized identification, the proposed algorithm may provide useful insights for large-scale optimization and learning problems with limited-precision or quantized feedback.
Its low-complexity recursive structure may provide a starting point for developing efficient methods when projection-based or computationally intensive schemes are impractical.
Future work will extend the proposed framework to more general quantization schemes, nonlinear and time-varying systems, and distributed identification under communication constraints. 
It is also of interest to investigate its potential as a low-complexity surrogate for large-scale learning and optimization with limited-precision information.

\appendix

\section{Properties of $p(\cdot)$ and $\rho(\cdot)$}\label{app:lem:mills}

\begin{lemma}\label{lem:mills}
Under Assumption~\ref{ass:noise}, $p(\cdot)$ defined in \eqref{eq:p-rho} is twice continuously
differentiable, $\rho(\cdot)$ is globally Lipschitz,
and the following bounds hold:
\begin{enumerate}[label=\roman*)]
\item 
$ 0<p(x)\le \sqrt{\frac{2}{\pi}}+|x|,\ \forall x\in\R; $
\item 
$ -1< p'(x)< 0,\ \forall x\in\R; $
\item 
$ 0<\rho(x)\leq \rho(0)=\frac{2}{\pi\sigma^2},\ \forall x\in\R.$
\end{enumerate}
\end{lemma}

\vspace{-3mm}
\begin{pf}
The smoothness of $p(\cdot)$ follows directly from the definitions of $f(\cdot)$ and $F(\cdot)$. 
i and ii can be directly inferred from \cite[Lemma 1, Corollary 1]{Li2025Recursive}.

\textit{iii})
Since $f(x)$ is an even function and $F(-x)=1-F(x)$, $\rho(x)$ is an even function.
For $x>0$,
\begin{equation*}
\begin{aligned}
\frac{\rm{d}\log  \rho(x)}{\rm{d}x} 
=&\  2\frac{f'(x)}{f(x)}-\frac{F'(x)}{F(x)}+\frac{F'(x)}{1-F(x)}\\
=&\ -2x-p(x)+p(-x).
\end{aligned}
\end{equation*}
Moreover, since $p'(x)>-1$ for all $x\in\R$, we have
$$
p(-x)-p(x)
=-\int_{-x}^{x}p'(t)\,dt
<\int_{-x}^{x}1\,dt
=2x,
$$
and 
$
\frac{\rm{d}}{\rm{d}x}\log\rho(x)<0, \forall x>0.
$

Therefore, $\rho'(x)<0$ and $\rho$ is strictly decreasing on $[0,\infty)$, and hence
$$
0<\rho(x)\le \rho(0)= \frac{2}{\pi\sigma^2},
\ \forall x\in\mathbb R.
$$
It remains to prove that $\rho$ is globally Lipschitz. Since $\rho$ is differentiable, it suffices to show that $\rho'$ is bounded on $\R$. By continuity, $\rho'$ is bounded on $[0,1]$. 
For $x\ge1$, using $x\leq p(-x)\leq x+\frac{1}{x}\leq x+1$ and $p(x)\le 2f(x) $, we have
$$
\begin{aligned}
0>\rho'(x)
=&-\frac{1}{\sigma^2}p(x)p(-x)\bigl(2x+p(x)-p(-x)\bigr)\\
\geq & -\frac{1}{\sigma^2}2(x+1)\left(2x+2f(x)-x\right)f(x)\\
\geq & -\frac{2(x+1)^2f(x)}{\sigma^2},
\end{aligned}
$$
where the last term is bounded on $[1,\infty)$.
Since $\rho$ is even, $\rho'$ is odd, and thus $\rho'$ is bounded on $\R$. Therefore, $\rho$ is globally Lipschitz.
The proof is completed.
\end{pf}
\vspace{-7mm}
\section{Proof of Theorem~\ref{thm:pilot-high}}\label{app:thm:pilot-high}
\vspace{-7mm}
\begin{pf}
Throughout the proof, write $\gamma=\gamma(b(\theta))>0$.
All constants implicit in $O(\cdot)$ are deterministic unless
an almost sure bound is explicitly indicated. They may depend on
the fixed parameter $\theta$ and the moment order, but are not
needed to implement the algorithm.
By Lemma~\ref{lem:mills}, we have
\begin{equation}\label{eq:pilot-growth}
 \|g_t(z_{t-1})\|=O(1+\|\tilde z_{t-1}\|).
\end{equation}
Since $b(\theta)\ge 2(M\|\theta\|+|C|)$, the inequality in
\cite[Eq.~(18)]{Li2025Recursive}, expressed in terms of the
standard normal density and distribution function, gives
\begin{equation}\label{eq:pilot-drift}
 \tilde z_{t-1}^{\top}
 \E[g_t(z_{t-1})\mid\Fcal_{t-1}]
 \le -\gamma(\phi_t^\top\tilde z_{t-1})^2.
\end{equation}
This inequality holds for every $\Fcal_{t-1}$-measurable
$z_{t-1}$.

To apply Assumption~\ref{ass:input}, we first bound the
conditional moments of the estimation error over $N$ consecutive
iterations. Fix an integer $r\ge1$, with the convention
$\|x\|^0=1$. For the moment, suppose that, uniformly for
$k<t\le k+N$,
$
 \frac{\beta_t}{t}\ge\frac{d}{k+N},\ 
 \frac{\beta_t}{t}=O(h)$, 
where $d>0$ and $h\in\{k^{-\frac{3}{4}},k^{-1}\}$. The same argument
applies on any event in $\Fcal_k$ on which these bounds hold
throughout the window.
By \eqref{eq:pilot-growth} and \eqref{eq:pilot}, iterating
$1+\|\tilde z_t\|\le(1+O(h))(1+\|\tilde z_{t-1}\|)$ over
at most $N$ steps yields
\begin{equation}\label{eq:pilot-window-increment}
 \max_{0\le j\le N}\|\tilde z_{k+j}-\tilde z_k\|
 =O(h)(1+\|\tilde z_k\|).
\end{equation}
Let $\upsilon_t=\tilde z_t-\tilde z_{t-1}$.
The second-order remainder in the expansion of
$\|\tilde z_{t-1}+\upsilon_t\|^{2r}$ is bounded in absolute
value by
$ O\!\left(\|\tilde z_{t-1}\|^{2r-2}\|\upsilon_t\|^2+\|\upsilon_t\|^{2r}\right)$.
            
Using the predictability of $\beta_t$, \eqref{eq:pilot-growth}
and \eqref{eq:pilot-drift}, we obtain
\begin{equation}\label{eq:pilot-one-step-exp-short}
\begin{aligned}
&\E[\|\tilde z_t\|^{2r}\mid\Fcal_{t-1}]\\
\le& \|\tilde z_{t-1}\|^{2r}
-\frac{2rd\gamma}{k+N}
\|\tilde z_{t-1}\|^{2r-2}(\phi_t^\top\tilde z_{t-1})^2\\
& +O(h^2)\bigl(\|\tilde z_{t-1}\|^{2r}
+\|\tilde z_{t-1}\|^{2r-2}\bigr)+O(h^{2r}).
\end{aligned}
\end{equation}
For $1\le j\le N$, let
$H_{k,j}(v)=\|v\|^{2r-2}(\phi_{k+j}^\top v)^2$.
Since $\|\nabla H_{k,j}(v)\|\le 2rM^2\|v\|^{2r-1}$,
the mean value theorem and \eqref{eq:pilot-window-increment} yield that, there exists $\xi\in(0,1)$, such that
\begin{align*}
&\ |H_{k,j}(\tilde z_{k+j-1})-H_{k,j}(\tilde z_k)|\\
\leq & \  \| \nabla H_{k,j}\left(\tilde z_k+\xi (\tilde z_{k+j-1}-\tilde z_k)\right)\|\cdot \|\tilde z_{k+j-1}-\tilde z_k \| \\
\le &\ O(h)(1+\|\tilde z_k\|)(\|\tilde z_k\|+h)^{2r-1}\\
\le &\ O(h)(\|\tilde z_k\|^{2r}+\|\tilde z_k\|^{2r-2})+O(h^{2r}).
\end{align*}
As $\dfrac{1}{k}\le h$, multiplying this bound by $\dfrac{1}{k+N}$
gives an error of the same order as the remainder in
\eqref{eq:pilot-one-step-exp-short}, with $\tilde z_k$
in place of $\tilde z_{t-1}$. 
Also, under Assumption~\ref{ass:input}, $
 \sum_{j=1}^N H_{k,j}(\tilde z_k)
 \ge N\delta\|\tilde z_k\|^{2r}
$. Summing
\eqref{eq:pilot-one-step-exp-short} over the window, taking conditional expectations given $\Fcal_k$, and using \eqref{eq:pilot-window-increment} in the remainder, we obtain
\begin{equation}\label{eq:pilot-window}
\begin{aligned}
 &\ \E[\|\tilde z_{k+N}\|^{2r}\mid\Fcal_k]\\
 \le&\  \left(1-\frac{2rd\gamma\delta N}{k+N}+O(h^2)\right)
          \|\tilde z_k\|^{2r}\\
 &\ +O(h^2)\|\tilde z_k\|^{2r-2}+O(h^{2r}).
\end{aligned}
\end{equation}
We first use \eqref{eq:pilot-window} to show that the step size $\beta_k$ eventually becomes constant.
Since \eqref{eq:pilot-gain} gives $\beta_0\le\beta_t\le\beta_0t^{\frac{1}{4}}$, we may take $d=\beta_0$ and $h=k^{-\frac{3}{4}}$ in \eqref{eq:pilot-window}.
Fix $0<q<\min\{2\beta_0\gamma\delta, \dfrac{1}{2}\}$.
We claim that for every fixed positive integer $r$,
\begin{equation}\label{eq:pilot-prelim}
 \E\|\tilde z_k\|^{2r}=O(k^{-rq}).
\end{equation}
Indeed, the assertion for $r=0$ is immediate. Assuming it for
$r-1$ and taking expectations in \eqref{eq:pilot-window} gives
\begin{align*}
 \E\|\tilde z_{k+N}\|^{2r}
 &\le\left(1-\frac{2r\beta_0\gamma\delta N}{k}
          +O(k^{-3/2})\right)\E\|\tilde z_k\|^{2r}\\
 &\quad+O(k^{-1-rq}),
\end{align*}
since $\dfrac{3}{2}+(r-1)q>1+rq$ and $\dfrac{3r}{2}>1+rq$.
As $2r\beta_0\gamma\delta>rq$, comparison with a sufficiently large multiple of $k^{-rq}$ on each residue class modulo $N$ proves \eqref{eq:pilot-prelim}. 
Here we used
$(k+N)^{-rq}=k^{-rq}(1-\dfrac{rqN}{k}+O(k^{-2}))$; all finite-time
moments exist by \eqref{eq:pilot-growth} and \eqref{eq:pilot-gain}.

Set $ \beta_*=\beta_0(\lfloor B(\theta)\rfloor+1),\ 
 A_k=\{\|\tilde z_k\|\le (\log(k+1))^{-2}\}$.
By construction, $2\beta_*\gamma\delta>1$. 
Since \eqref{eq:pilot-prelim} holds for any positive integer $r$, for any $m>0$, we may choose $r$ sufficiently large such that $rq>m$.
Then, Markov's inequality and \eqref{eq:pilot-prelim} give
\begin{equation}\label{eq:pilot-bad}
 \mathbb P(A_k^c)
 \le O(k^{-rq}\log^{4r}(k+1))
 =O(k^{-m}).
\end{equation}
On $A_k$, \eqref{eq:pilot-window-increment} with $h=k^{-3/4}$
implies that $\|\tilde z_{t-1}\|=O((\log k)^{-2})$
uniformly for $k<t\le k+N$. Since the function in \eqref{eq:pilot-gamma} is positive and
locally Lipschitz on $(0,\infty)$, $B$ is locally Lipschitz at $\theta$. 
Hence, uniformly over the same window,
\[
 B(z_{t-1})+\frac{1}{\log(t+1)}
 =B(\theta)+\frac{1}{\log k}+O((\log k)^{-2}).
\]
Since $1/\log k$ dominates the perturbation $O((\log k)^{-2})$, the right-hand side lies strictly between $B(\theta)$ and $\lfloor B(\theta)\rfloor+1$ for all sufficiently large $k$, even when $B(\theta)$ is an integer.
As $t^{1/4}$ eventually exceeds $\beta_*/\beta_0$, we have $\beta_t=\beta_*$ throughout the window on $A_k$.
By \eqref{eq:pilot-bad} and the Borel--Cantelli lemma \cite{chow1997probability},
$A_k$ holds eventually almost surely. 
Hence, almost surely, $z_k\to\theta$ and $\beta_k=\beta_*$ for all sufficiently large $k$.

To obtain \eqref{eq:pilot-moments}, we now apply
\eqref{eq:pilot-window} on $A_k$ with $d=\beta_*$ and $h=k^{-1}$.
Since $A_k\in\Fcal_k$, we multiply the conditional inequality
by $\mathbf 1_{A_k}$ and take expectations.
On the complementary event, the Cauchy--Schwarz inequality,
\eqref{eq:pilot-prelim} and \eqref{eq:pilot-bad} imply
\begin{align*}
 \E[\mathbf 1_{A_k^c}\|\tilde z_{k+N}\|^{2r}]
 &\le (\E\|\tilde z_{k+N}\|^{4r})^{1/2}
       \mathbb P(A_k^c)^{1/2}\\
 &=O(k^{-r-1}),
\end{align*}
where we take $m=2r+2$. Combining the two estimates yields,
for all sufficiently large $k$,
\begin{align*}
 \E\|\tilde z_{k+N}\|^{2r}
 &\le\left(1-\frac{2r\beta_*\gamma\delta N}{k}
                 +O(k^{-2})\right)\E\|\tilde z_k\|^{2r}\\
 &\quad+O(k^{-2})\E\|\tilde z_k\|^{2r-2}+O(k^{-r-1}).
\end{align*}
For $r=1$, the last two terms are $O(k^{-2})$. For $r>1$,
they are $O(k^{-r-1})$ provided that \eqref{eq:pilot-moments}
holds for $r-1$. Since $2r\beta_*\gamma\delta>r$, comparison
with a sufficiently large multiple of $k^{-r}$ on each residue
class modulo $N$ proves \eqref{eq:pilot-moments} by induction.

It remains to prove \eqref{eq:pilot-as}. Let
$X_k=k\|\tilde z_k\|^2$. On $A_k$, for all sufficiently large
$k$, \eqref{eq:pilot-window} with $r=1$, $d=\beta_*$
and $h=k^{-1}$ gives
$$
\E[X_{k+N}-X_k\mid\Fcal_k] \le -N(2\beta_*\gamma\delta-1)\|\tilde z_k\|^2+O(k^{-1}).
$$
Moreover, \eqref{eq:pilot-window-increment} with $h=k^{-1}$
and $\|\tilde z_k\|\le1$ on $A_k$ give
\[
 |X_{k+N}-X_k|=O(\|\tilde z_k\|+k^{-1}).
\]
Thus the increments are uniformly bounded on $A_k$.
For $0<\tau\le1$, Taylor's formula for the exponential
function yields, on $A_k$,
\begin{align*}
 &\ \E[\exp\{\tau(X_{k+N}-X_k)\}\mid\Fcal_k]\\
 \le &\  1-\tau N(2\beta_*\gamma\delta-1)\|\tilde z_k\|^2 +O(\tau^2)\|\tilde z_k\|^2+O(\tau/k),
\end{align*}
where the bounds are uniform in $\tau$. Fix $\tau>0$
small enough that the coefficient of $\|\tilde z_k\|^2$
is negative. Then, on $A_k$, we have
$
 \E[e^{\tau X_{k+N}}\mid\Fcal_k]
 \le (1+O(k^{-1}))e^{\tau X_k}$.
Fix a sufficiently large deterministic integer $\ell$ and let
$G_j=\bigcap_{i=0}^j A_{\ell+iN}$. For $k=\ell+jN$,
$G_{j+1}\subseteq G_j\subseteq A_k$ and $G_j\in\Fcal_k$. Thus
\begin{align*}
 \E[\mathbf 1_{G_{j+1}}e^{\tau X_{k+N}}]
 &\le(1+O(k^{-1}))\E[\mathbf 1_{G_j}e^{\tau X_k}].
\end{align*}
Iteration gives $\E[\mathbf 1_{G_j}e^{\tau X_k}]=O(k^p)$
for some $p>0$, since $\sum_{i=0}^{j-1}(\ell+iN)^{-1}=O(\log k)$.
Consequently,
$$
 \mathbb P\bigl(G_j\cap\{\tau X_k>(p+2)\log k\}\bigr)
 =O(k^{-2}).
$$
By the Borel--Cantelli lemma, almost surely on $\bigcap_{j\ge0}G_j$, we have $X_{\ell+jN}=O(\log(\ell+jN))$.
This implication holds simultaneously for all sufficiently large deterministic $\ell$ by countability. Since $A_k$ holds eventually almost surely, the bound applies to every residue class modulo $N$, proving \eqref{eq:pilot-as}.
\end{pf}

\vspace{-7mm}
\section{Proof of Lemma~\ref{lem:local}}\label{app:lem:local}
\vspace{-7mm}
\begin{pf}
Fix $r_0>0$ and define the interval
$$
K_{r_0}
\triangleq
\left[-\frac{M(\norm{\theta}+r_0)+\abs{C}}{\sigma},\,\frac{M(\norm{\theta}+r_0)+\abs{C}}{\sigma}\right].
$$
If $\norm{\vartheta-\theta}\le r_0$, then both $m_k(\vartheta)$ and $m_k(\theta)$ belong to $K_{r_0}$.

i. By $
\abs{m_k(\vartheta)}
\le
\frac{M\norm{\theta}+\abs{C}}{\sigma}+\frac{M}{\sigma}\norm{\vartheta-\theta}
$, there exists $C_g>0$ such that \ref{lem:local:g-global} holds.

ii.
Taking the conditional expectation over $s_k\in\{\pm1\}$ and using the mean value theorem \cite{Zorich2016Mathematical}, for some $\zeta_k$ between $m_k(\vartheta)$ and $m_k(\theta)$, we have
\begin{equation*}
\begin{aligned}
&\bar g_k(\vartheta)\\
=&
\frac{\phi_k}{\sigma}\!\Big(\!F(m_k(\theta))p(m_k(\vartheta))\!-\!(1\!-\!F(m_k(\theta)))p(\!-m_k(\vartheta))\!\Big)\!\\
=&
-\frac{\phi_k}{\sigma}q(m_k(\vartheta))\bigl(F(m_k(\vartheta))-F(m_k(\theta))\bigr)\\
=&
-\frac{1}{\sigma^2}f(\zeta_k)q(m_k(\vartheta))\phi_k \phi_k^\top(\vartheta-\theta)\\
=&
-I_k(\vartheta)(\vartheta-\theta)\\
&-\frac{1}{\sigma^2}q(m_k(\vartheta))\bigl(f(\zeta_k)-f(m_k(\vartheta))\bigr)\phi_k\phi_k^\top(\vartheta-\theta),
\end{aligned}
\end{equation*}
where $q(\cdot)$ is defined by \eqref{eq:p-rho}.
Since $q(\cdot)$ and $f'(\cdot)$ are bounded on $K_{r_0}$,
the mean value theorem implies that there exists $L_g>0$
such that
$
\bar g_k(\vartheta)
=
-I_k(\vartheta)(\vartheta-\theta)+r_k(\vartheta)$,
where $\norm{r_k(\vartheta)}\leq L_g\norm{\vartheta-\theta}^2$.

Moreover, according to \eqref{eq:gradient}, $|p'(x)|\le1$ implies
$$
\|g_k(\vartheta)-g_k(\theta)\|
\le
\frac{M^2}{\sigma^2}\|\vartheta-\theta\|.
$$
Since $\bar g_k(\theta)=0$, taking conditional expectations
gives
$$
\|\bar g_k(\vartheta)\|
\le
\frac{M^2}{\sigma^2}\|\vartheta-\theta\|,
\  \forall\vartheta\in\mathbb R^n.
$$
iii. 
Let $L_\rho$ be a global Lipschitz constant of $\rho$,
whose existence follows from Lemma~\ref{lem:mills}.
Then, for every $\vartheta\in\mathbb R^n$, there exists $L_I=\frac{L_\rho M^3}{\sigma}$ such that
$$
\begin{aligned}
\|I_k(\vartheta)-I_k(\theta)\|
&\le
L_\rho
|m_k(\vartheta)-m_k(\theta)|\,\|\phi_k\|^2\\
&\le L_I \|\vartheta-\theta\|.
\end{aligned}
$$
iv. 
The conditional second-moment matrix can be written as $ B_k(\vartheta)=b_k(\vartheta)\phi_k\phi_k^\top$, where $
b_k(\vartheta)
=
\frac{1}{\sigma^2}\Big(F(m_k(\theta))p^2(m_k(\vartheta))+(1-F(m_k(\theta)))p^2(-m_k(\vartheta))\Big)$.

At $\vartheta=\theta$, $B_k(\theta)$ reduces to
$$
B_k(\theta)
\!=\!
\frac{\phi_k\phi_k^\top}{\sigma^2}\!\left(\frac{f(m_k(\theta))^2}{F(m_k(\theta))}\!+\!\frac{f(m_k(\theta))^2}{1\!-\!F(m_k(\theta))}\right)
\!=\!
I_k(\theta).
$$
Since $p'(\cdot)$ is bounded on $K_{r_0}$ under Lemma \ref{lem:mills}, there exists $L_B>0$ such that
$$
\norm{B_k(\vartheta)-I_k(\theta)}\le L_B\norm{\vartheta-\theta},\ \forall \norm{\vartheta-\theta}\le r_0.
$$
Under Lemma \ref{lem:mills}, the linear growth of $p(\cdot)$ implies that, for some $C_B>0$,
$
\norm{B_k(\vartheta)}\le C_B\bigl(1+\norm{\vartheta-\theta}^2\bigr),\ \forall \vartheta\in \R^n$.
The proof is completed.
\end{pf}
\vspace{-7mm}
\section{Proof of Lemma~\ref{lem:bias-accum}}\label{app:lem:bias-accum}
\vspace{-7mm}
\begin{pf}
Let $\Gamma_{k-1}=\{\norm{z_{k-1}-\theta}\le r_0\}$. 
Then, on $\Gamma_{k-1}$, \ref{lem:local:gbar} of Lemma \ref{lem:local} yields
$
\norm{\omega_k}
=O\big(\norm{z_{k-1}-\theta}^2\big).
$

On $\Gamma_{k-1}^c$, using \ref{lem:local:gbar} of Lemma \ref{lem:local} and the boundedness of $I_k(\cdot)$, we have
$$
\begin{aligned}
\norm{\omega_k}\le &
\norm{\bar g_k(z_{k-1})}+\norm{I_k(z_{k-1})}\norm{z_{k-1}-\theta}\\
=&\  O(\norm{z_{k-1}-\theta}^2).
\end{aligned}
$$
Hence, $\norm{\omega_k}=O\left(\norm{z_{k-1}-\theta}^2\right)
\ \text{for all }k$.

Therefore, by Theorem \ref{thm:pilot-high}, for $r=2$ and $4$, $\E\norm{\omega_k}^r = O(k^{-r})$ holds. Minkowski's inequality \cite{williams1991probability} then gives
$$
\bigl(\E\norm{W_k}^r\bigr)^{1/r}
\leq
\sum_{t=1}^k \bigl(\E\norm{\omega_t}^r\bigr)^{1/r}
=
O(\log k),\ r=2,4.
$$
The proof is completed.
\end{pf}
\vspace{-7mm}
\section{Proof of Lemma~\ref{lem:mart-approx}}\label{app:lem:mart-approx}
\vspace{-7mm}
\begin{pf}
Since $\E[\eta_t\mid\Fcal_{t-1}]=0$, $\{\mathcal M_k,\Fcal_k\}$ is an $\R^n$-valued martingale with predictable quadratic variation
\begin{equation*}
\begin{aligned}
\langle \mathcal M\rangle_k =&\ 
\sum_{t=1}^k \E[\eta_t\eta_t^\top\mid\Fcal_{t-1}]\\
=&\ 
\sum_{t=1}^k\Bigl(B_t(z_{t-1})-\bar g_t(z_{t-1})\bar g_t(z_{t-1})^\top\Bigr)\\
=&\ 
J_k+\mathcal H_k.
\end{aligned}
\end{equation*}
where $\mathcal H_k$ is defined in \eqref{def:H_k}.
Let $\Gamma_t=\{\norm{z_t-\theta}\le r_0\}$. 
By \ref{lem:local:eq:B} of Lemma \ref{lem:local} and Theorem~\ref{thm:pilot-high}, we have
$$
\begin{aligned}
&\E\|B_t(z_{t-1})-I_t(\theta)\|^2\\
\leq &
L_B^2 \E\!\left[\|z_{t-1}\!-\!\theta\|^2\mathbf 1_{\Gamma_{t\!-\!1}}\!\right]
\!+\!
\E\!\left[\!\bigl(\!\|B_t(z_{t-1})\|\!+\!\|I_t(\theta)\|\!\bigr)^2\mathbf 1_{\Gamma_{t\!-\!1}^c}\!\right] \\
=&
O\left(t^{-1}\right)
+
O\left( \E\left[\bigl(1+\|z_{t-1}-\theta\|^2\bigr)^2\mathbf 1_{\Gamma_{t-1}^c}\right]\right) \\
\leq &
O\!\left(t^{-1}\right)
\!+\!
O\!\left(\! \E \! \left[\!\left(1\!+\!r_0^{-2}\right)^2 \! \|z_{t-1}-\theta\|^4\mathbf 1_{\Gamma_{t\!-\!1}^c}\right]\right) \!=\!
O\!\left(t^{-1}\right)\!.
\end{aligned}
$$
and, by the same decomposition, we get $ \E\|B_t(z_{t-1})-I_t(\theta)\|^4 = O(t^{-2})$.

By the global bound in Lemma~\ref{lem:local} and Theorem~\ref{thm:pilot-high}, we obtain
\begin{equation*}
\E\|\bar g_t(z_{t-1})\bar g_t(z_{t-1})^\top\|^2
=
\E\|\bar g_t(z_{t-1})\|^4
=
O(t^{-2}),
\end{equation*}
and
\begin{equation*}
\E\|\bar g_t(z_{t-1})\bar g_t(z_{t-1})^\top\|^4
=
\E\|\bar g_t(z_{t-1})\|^8
=
O(t^{-4}).
\end{equation*}
Hence, by $J_k=\sum_{t=1}^k I_t(\theta) $ and Minkowski's inequality, for $r=2,4$, we get
\begin{equation*}
\begin{aligned}
\bigl(\E\norm{\mathcal H_k}^r\bigr)^{1/r}
\le &
\sum_{t=1}^k\bigl(\E\|B_t(z_{t-1})-I_t(\theta)\|^r\bigr)^{1/r}\\
+&
\sum_{t=1}^k\bigl(\E\|\bar g_t(z_{t-1})\bar g_t(z_{t-1})^\top\|^r\bigr)^{1/r}
=
O(k^{\frac{1}{2}}),
\end{aligned}
\end{equation*}
which proves \ref{eq:Hk}.

Since $\|J_k^{-1}\|=O(k^{-1})$, we have
\begin{equation*}
\E\norm{J_k^{-\frac{1}{2}}\mathcal H_kJ_k^{-\frac{1}{2}}}^4
\le
O(k^{-4})\E\norm{\mathcal H_k}^4
=
O(k^{-2}).
\end{equation*}
Therefore, using Markov's inequality \cite[Theorem 4.1.1]{chow1997probability}, for every $\varepsilon>0$, we have
\begin{equation*}
\!\sum_{k=1}^\infty \!
\Prob\!\left(
\norm{J_k^{-\frac{1}{2}}\!\mathcal H_kJ_k^{-\frac{1}{2}}\!}\!>\!\varepsilon \!
\right)
\!\le \!
\varepsilon^{-\!4}\!\sum_{k=1}^\infty
\E\! \norm{J_k^{-\frac{1}{2}}\mathcal H_kJ_k^{-\frac{1}{2}}}^4
\!<\!
\infty.
\end{equation*}
By the Borel-Cantelli lemma,
\ref{eq:bracket-relative-as} holds.

Next, for $r\in\{2,4,6,8\}$, by \ref{lem:local:g-global} of Lemma \ref{lem:local}, \eqref{def:eta_k&M_k} and conditional Jensen's inequality \cite{williams1991probability}, we get
\begin{equation*}
\begin{aligned}
&\E[\|\eta_t\|^r\mid\Fcal_{t-1}]\\
\le\ &
2^{r-1}\E[\|g_t(z_{t-1})\|^r\mid\Fcal_{t-1}]
+
2^{r-1}\|\bar g_t(z_{t-1})\|^r
\\
\le\;&
2^r\E[\|g_t(z_{t-1})\|^r\mid\Fcal_{t-1}]\\
=\;&
O(1)+O(\|z_{t-1}-\theta\|^r).
\end{aligned}
\end{equation*}
Using Theorem~\ref{thm:pilot-high}, we obtain that, for $r=2,4,6,8$, $
\E\|\eta_t\|^r
\le O(1)+O\!\left(\E\|z_{t-1}-\theta\|^r\right)
=O(1)$.

Since $\mathcal M_k=\sum_{t=1}^k \eta_t$ and $\{\eta_t,\Fcal_t\}$ is a martingale difference sequence, 
for $i<j$,
$$
\E[\eta_j^\top \eta_i]
=
\E\!\left[\E[\eta_j^\top \eta_i| \Fcal_{j-1}]\right]
=
\E\!\left[\eta_i^\top \E[\eta_j|\Fcal_{j-1}]\right]
=
0.
$$
Hence,
$$
\E\norm{\mathcal M_k}^2
=
\sum_{t=1}^k \E\norm{\eta_t}^2
=
O(k).
$$
For $r\in\{2,4\}$, the Burkholder-Rosenthal inequality for $\R^n$-valued martingales \cite{Pinelis1994Optimum}, together with conditional Jensen's inequality, implies that there exist constants $C_r>0$ such that
\begin{equation*}
\begin{aligned}
\E\|\mathcal M_k\|^{2r}
\le &
C_r
\left[
\E\Bigl(\sum_{t=1}^k \E[\|\eta_t\|^2 |\Fcal_{t-1}]\Bigr)^{r}
+
\sum_{t=1}^k \E\|\eta_t\|^{2r}
\right]\\
=&C_r
\E\Bigl(\sum_{t=1}^k \E[\|\eta_t\|^2 |\Fcal_{t-1}]\Bigr)^{r}
+
O(k)\\
\le\;&
C_r k^{r-1}\sum_{t=1}^k
\E\Bigl(\E[\|\eta_t\|^2 |\Fcal_{t-1}]\Bigr)^{r} +O(k)
\\
\le\;&
O(k^{r-1})\sum_{t=1}^k \E\|\eta_t\|^{2r}+O(k)
=
O(k^{r}),
\end{aligned}
\end{equation*}
and the case $\E\|\mathcal M_k\|^6=O(k^3)$ then follows from H\"older's inequality, so \ref{eq:M-mom} is proved.
The proof is completed.
\end{pf}

\vspace{-7mm}
\section{Proof of Lemma \ref{lem:J-growth}}\label{app:lem:J-growth}
\vspace{-7mm}
\begin{pf}
By Assumption~\ref{ass:input}, $
|m_k(\theta)|
\le
\frac{M\|\theta\|+|C|}{\sigma}$ is bounded.
Since $\rho(\cdot)$ is continuous, bounded and positive on the compact interval
$[-\frac{M\|\theta\|+|C|}{\sigma},\frac{M\|\theta\|+|C|}{\sigma}]$ under Lemma \ref{lem:mills}, there exist constants $0<\underline\rho\le \overline\rho<\infty$
such that
$$
\!J_k
\!=\!
\sum_{t=1}^k \! I_t(\theta)
\!\geq\!
\underline\rho\sum_{t=1}^k \phi_t\phi_t^\top
\!\geq\!
\underline\rho N\delta \Big\lfloor \frac{k}{N}\Big\rfloor I
\!\geq\!
\frac{1}{2}\underline\rho\,\delta k I, k\!\ge\! 2N,\!
$$
and
$
J_k
\leq
\overline\rho\sum_{t=1}^k \phi_t\phi_t^\top
\leq
\overline\rho M^2 k I.
$

Taking expectations gives the same deterministic upper and lower bounds for $\mathcal J_k$. The orders of the inverses and square roots of $J_k$ and $\mathcal J_k$ follow immediately.
The proof is completed.
\end{pf}

\vspace{-7mm}

\section{Proof of Lemma~\ref{lem:J-track-mom}}\label{app:lem:J-track-mom}
\vspace{-7mm}
\begin{pf}
Let $D_t\triangleq I_t(z_{t-1})-I_t(\theta)$.
Then, 
$ \widehat J_k-J_k=\lambda I+\sum_{t=1}^kD_t $.

By \ref{lem:local:I-lipschitz} of Lemma~\ref{lem:local}, $
\|D_t\|\le L_I\|z_{t-1}-\theta\|$.
Hence, Theorem~\ref{thm:pilot-high} implies, for
$r\in\{1,2,3,4\}$ and $t\ge2$,
$$
\E\|D_t\|^{2r}
\le
L_I^{2r}\E\|z_{t-1}-\theta\|^{2r}
=
O(t^{-r}).
$$
Therefore, by Minkowski's inequality,
$$
\begin{aligned}
\Big(\E\norm{\widehat J_k-J_k}^{2r}\Big)^{\frac{1}{2r}}
\le & O(1)+\sum_{t=1}^k \Big(\E\norm{D_t}^{2r}\Big)^{\frac{1}{2r}}\\
\le & O\left(\sum_{t=1}^k t^{-\frac{1}{2}}\right)
=O(\sqrt{k}),
\end{aligned}
$$
which yields \ref{eq:Jtrack-rth}.
Further, by Lemma~\ref{lem:J-growth},
\begin{equation*}
\begin{aligned}
\|\mathcal A_k\|=&\ \|J_k^{-1/2}(\widehat J_k-J_k)J_k^{-1/2}\|\\
\le&\ 
\|J_k^{-1/2}\|^2\|\widehat J_k-J_k\|\\
=&\ 
O\left(k^{-1}\right)\|\widehat J_k-J_k\|.
\end{aligned}
\end{equation*}
Then, \ref{eq:A-rth} can be obtained using \ref{eq:Jtrack-rth} directly.
\\
Let $ \Omega_k\triangleq \{\norm{\mathcal A_k}\le \frac{1}{2}\}$.
On $\Omega_k$, the matrix $I+\mathcal A_k$ is invertible and satisfies
$\norm{(I+\mathcal A_k)^{-1}}\le 2$.
Since $ \widehat J_k=J_k^{\frac{1}{2}}(I+\mathcal A_k)J_k^{\frac{1}{2}}$, we have
\begin{equation*}
\|\widehat J_k^{-1}\|=\|J_k^{-\frac{1}{2}}(I+\mathcal A_k)^{-1}J_k^{-\frac{1}{2}}\|\le 2\|J_k^{-1}\|=O\left(k^{-1}\right),
\end{equation*}
and
$
\E\bigl[\|\widehat J_k^{-1}\|^4\mathbf 1_{\Omega_k}\bigr]
=
O(k^{-4}).
$

On $\Omega_k^c$, by $\widehat J_k \geq \lambda I$ and \ref{eq:A-rth}, we obtain $
\|\widehat J_k^{-1}\|\le \lambda^{-1}$, and hence,
$$
\E\bigl[\|\widehat J_k^{-1}\|^4\mathbf 1_{\Omega_k^c}\bigr]
\le
\lambda^{-4}\Prob(\Omega_k^c)\le \lambda^{-4} 2^8\E\norm{\mathcal A_k}^8
\!=\!
O(k^{-4}).
$$
Combining the above two estimates, we finally get
$$
\E\|\widehat J_k^{-1}\|^4
=
\E\bigl[\|\widehat J_k^{-1}\|^4\mathbf 1_{\Omega_k}\bigr]
+
\E\bigl[\|\widehat J_k^{-1}\|^4\mathbf 1_{\Omega_k^c}\bigr]
=
O(k^{-4}),
$$
which proves \ref{eq:Jinv-4}.
The proof is completed.
\end{pf}

\bibliographystyle{unsrt}        
\bibliography{references}           

\end{document}